\documentclass{amsart}
\usepackage{amsmath,bm,xcolor,verbatim}
\usepackage{amsthm}
\usepackage{amssymb}
\usepackage{amsfonts}
\usepackage{graphicx}
\usepackage{mathrsfs,bm,amscd}
\usepackage{latexsym}
\usepackage{color}
\usepackage{marginnote}
\usepackage{hyperref}
\usepackage{mathtools}
\usepackage{enumerate}
\usepackage{MnSymbol}
\usepackage{float}

\usepackage[all]{xy}

\numberwithin{equation}{section}
\theoremstyle{plain}
\newtheorem{thm}{Theorem}[section]
\newtheorem{prop}[thm]{Proposition}
\newtheorem{cor}[thm]{Corollary}
\newtheorem{lem}[thm]{Lemma}

\theoremstyle{definition}
\newtheorem{definition}[thm]{Definition}
\newtheorem{rem}[thm]{Remark}
\newtheorem{quest}[thm]{Question}

\newtheorem{example}[thm]{Example}

\newtheorem{prob}{Problem}
\newtheorem*{bprob*}{Bonus problem}

\def\R{\mathbb{R}}
\def\Z{\mathbb{Z}}
\def\N{\mathbb{N}}

\def\S{\mathbb{S}}
\def\C{\mathbb{C}}

\DeclareMathOperator{\diam}{diam}

\newcommand{\loc}{\mathrm{loc}}

\newcommand{\cC}{\mathcal{C}}

\begin{document}


\date{\today}

\title{Cantor Julia sets}
\author{Alastair N. Fletcher}
\email{afletcher@niu.edu}
\address{School of Mathematical and Statistical Sciences, Northern Illinois University, DeKalb, IL 60115-2888, USA}

\author{Vyron Vellis}
\email{vvellis@utk.edu}
\address{Department of Mathematics, The University of Tennessee, Knoxville, TN 37996}

\begin{abstract}
We survey the theory of Cantor sets that can arise as Julia sets of rational and uniformly quasiregular mappings, with particular emphasis on the interplay between dynamical, metric, and topological properties. In the plane, we review the characterization of Cantor Julia sets of polynomials and what is known for rational maps, their geometric properties and Hausdorff dimensions, and recent rigidity results. In higher dimensions, where uniformly quasiregular mappings provide the natural analogue of rational dynamics, we describe constructions realizing both tame and wild Cantor sets as Julia sets, and discuss geometric and topological obstructions to such realizations. Finally, we present a quasiregular taming result and discuss several open problems concerning the possible geometry, topology, and Hausdorff dimensions of Cantor Julia sets. 
\end{abstract}

\maketitle

\section{Introduction}
\label{s:intro}

A Cantor set is any metric space which is homeomorphic to the standard ternary Cantor set $\cC$. By a topological characterization of Brouwer \cite[Theorem 7.4]{Kechris}, a metric space is a Cantor set if and only if it is compact, perfect, and totally disconnected. Cantor sets are in a sense the largest $0$-dimensional sets: every compact metric space of topological dimension $0$ embeds in $\cC$.

By definition, there is only one Cantor set \emph{up to homeomorphism}. The situation is very different once a Cantor set is regarded as a subset of Euclidean space and one asks for homeomorphisms of the ambient space. Throughout, we write $\S^n = \R^n \cup \{\infty\}$ for the one-point compactification of $\R^n$, identified with the unit sphere in $\R^{n+1}$ via stereographic projection. For $n=2$ this is the Riemann sphere $\widehat{\C}$ on which rational maps act. Since a Cantor set is compact, a Cantor set in $\S^n$ can always be moved off $\infty$ by a M\"obius transformation, so for questions about Cantor sets themselves there is no difference between $\R^n$ and $\S^n$. The distinction matters only because the maps we iterate are defined on all of $\S^n$. In the plane, any two Cantor sets $X,Y \subset \R^2$ are \emph{ambiently} homeomorphic, that is, there is a homeomorphism $h:\R^2 \to \R^2$ with $h(X) = Y$, see \cite[Chapter 13]{Moisebook}.

In dimension $n\geq 3$ this fails. Antoine's necklace \cite{Antoine} is a Cantor set in $\R^3$ whose complement is not simply connected, so no homeomorphism of $\R^3$ can map it onto a Cantor set contained in a line. Such Cantor sets are called \emph{wild}, as opposed to \emph{tame}. The main question that we address in this survey
\begin{quote}
\emph{Which Cantor sets in $\S^n$ arise as Julia sets?}
\end{quote}
is therefore of a different character in the plane and in space. In $\R^2$ it is a question about the metric geometry of a Cantor set, whereas in $\R^n$, for $n\geq 3$, it is in addition a question about how the Cantor set is knotted in the ambient space.

\subsection*{Cantor Julia sets of rational maps}
It is well known that Julia sets of holomorphic maps are perfect. Moreover, Julia sets of rational maps satisfy a strong geometric form of perfectness known as \emph{uniform perfectness} introduced by Beardon and Pommerenke \cite{BeaPom}. A nondegenerate metric space $X$ is $C$-uniformly perfect if there exists $C\geq 1$ such that for all $x\in X$ and $r\in (0,\diam{X})$, we have $B(x,r)\setminus B(x,r/C) \neq \emptyset$. It is easy to see that uniform perfectness implies perfectness. It was proved independently by Eremenko \cite{Ere}, Hinkkanen \cite{Hin} and Ma\~n\'e and da Rocha \cite{MaRo} that the Julia set of a rational map of the $2$-sphere is uniformly perfect. Therefore, Julia sets of rational functions always contain a Cantor set which means that, from a topological point of view, a Cantor set is the smallest that a Julia set can be. =

\begin{figure}
    \begin{minipage}{0.4\textwidth}
        \centering
        \includegraphics[width=0.55\textwidth]{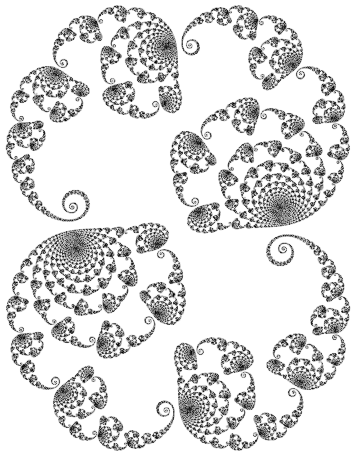}
    \end{minipage}
\begin{minipage}{0.4\textwidth}
        \centering
        \includegraphics[width=0.55\textwidth]{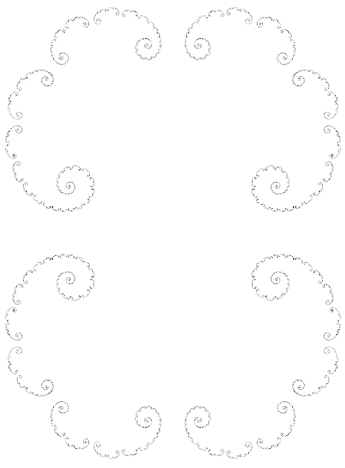}
    \end{minipage}
    \caption{The Julia set of $z^2+0.26$ (left) and the Julia set of $z^2+0.3$ (right).}
    \label{fig:Cant1}
\end{figure}

Cantor Julia sets are abundant. If $c$ lies outside the Mandelbrot set, then the Julia set of $z^2+c$ is a Cantor set. More generally, if every critical point of a polynomial is in the escaping set, then its Julia set is a Cantor set \cite[Theorem III.4.2]{CarGa}. See Figure \ref{fig:Cant1} for examples. The converse is false, as Brolin \cite{Brolin} showed with examples of real cubic polynomials whose Cantor Julia sets contain a critical point. The precise condition under which a polynomial Julia set is a Cantor set was only settled with the proof of the Branner--Hubbard conjecture. We recall this in Section~\ref{s:dim2}.

Given this abundance, it may come as a surprise that the most canonical Cantor set of all is \emph{not} a Julia set.

\begin{thm}
\label{thm:ternary}
The standard ternary Cantor set $\cC \subset \R \subset \widehat{\C}$ is not the Julia set of any rational map of degree at least two, nor of any transcendental entire or meromorphic function $f$.
\end{thm}

The transcendental case is easy and classical. If $w\in J(f)$ is not a Picard exceptional value of $f$, then by the Great Picard Theorem at the essential singularity at $\infty$ the set $f^{-1}(w)$ is infinite and discrete in $\C$, hence unbounded, and it lies in $J(f)$ by complete invariance. So Julia sets of transcendental entire or meromorphic functions are unbounded \cite{Ber93} and cannot equal $\cC$. For entire functions, by a theorem of Baker \cite{Bak75} the Julia set of a transcendental entire function is never totally disconnected. 

The rational case is proved in \cite{Fle1}, where it is deduced from a more general statement. A Cantor set in $\R$ is not the Julia set of a rational map if the ratios of the lengths of its complementary intervals form a discrete subset of $(0,\infty)$. This applies to every middle-$\lambda$ Cantor set. The idea is that the arithmetic of the gaps of such a set is too rigid for a holomorphic map to respect. We give the proof in Section~\ref{s:dim2}, and discuss the self-similar Cantor sets to which it does not apply in Section~\ref{s:open}, see Problem~\ref{prob:linear}.

\subsection*{Uniformly quasiregular maps}
Theorem~\ref{thm:ternary} is a statement about conformal rigidity rather than about geometry, and it evaporates as soon as a little flexibility is allowed. The natural flexible class is the \emph{uniformly quasiregular} (UQR) maps, those quasiregular maps $f\colon\S^n\to\S^n$ for which all iterates $f^m$ are $K$-quasiregular with a common $K$. See Section~\ref{s:qr} for definitions and background. By a theorem of Sullivan and Tukia, a UQR map of $\S^2$ is precisely a quasiconformal conjugate $h^{-1}\circ g\circ h$ of a rational map $g$, and hence
\begin{equation}
\label{eq:qc-closure}
\{\text{Julia sets of UQR maps of } \S^2\} \;=\; \{\,h(J(g)) : g \text{ rational},\ h \text{ quasiconformal}\,\}.
\end{equation}
Now $\cC$ is uniformly perfect and \emph{uniformly disconnected}, and by a theorem of the authors \cite{FV} every compact set in $\S^2$ with these two properties is the Julia set of a UQR map of $\S^2$. Together with Theorem~\ref{thm:ternary} this says that the inclusion of the rational Julia sets into the right-hand side of \eqref{eq:qc-closure} is strict, that is,
\begin{quote}
\emph{being the Julia set of a rational map is not a quasiconformal invariant of a subset of the sphere, but being the Julia set of a UQR map is.}
\end{quote}
So our main question already has a different answer in the UQR setting in dimension two, before any topology enters.

In dimension $n\ge 3$ there are no holomorphic maps to compare with, by Liouville's theorem, and UQR maps are the only available analogue of rational dynamics. Here both the metric and the topological aspects of the question are in play, and this is where most of the results surveyed below live.

We summarize the current state of knowledge below. Precise statements and references are given in the sections indicated.

\begin{enumerate}
\item \emph{Wild Cantor Julia sets exist.} Antoine's necklace is the Julia set of a UQR map of $\S^3$ \cite{FlWu}. More generally, for every $g\geq 0$ there is a UQR map of $\S^3$ whose Julia set is a Cantor set of genus $g$ in the sense of \v{Z}eljko \cite{Z1} and the local genus can be made non-constant on the Julia set \cite{FleSto22, FSV25}. See Sections~\ref{s:rn} and \ref{s:realize}.

\item \emph{Geometry is enough, if we don't care about dimension.} Every compact, uniformly perfect and uniformly disconnected set $X\subset \S^n$ is the Julia set of a hyperbolic UQR map of $\S^N$, where $N=n$ if $n=2$ and $N=n+1$ if $n\geq 3$ \cite{FV}, and the map can be taken to be of polynomial type \cite{Nic26}. The jump in dimension cannot be removed as stated. For example, the union of an Antoine's necklace and a tame Cantor set in $\R^3$ is uniformly perfect and uniformly disconnected, but it is not the Julia set of any hyperbolic UQR map of $\S^3$. See Sections~\ref{s:realize} and \ref{s:obstr}.

\item \emph{Topological obstructions.} If $f$ is a hyperbolic UQR map of $\S^3$ with Cantor Julia set, then $J(f)$ has finite genus, and every value of the local genus attained at one point of $J(f)$ is attained on a dense subset \cite{FSV25}. In particular, many of the wild Cantor sets of geometric topology, such as those with a single point of large local genus, are not Julia sets of hyperbolic UQR maps. See Section~\ref{s:obstr}.

\item \emph{Quasiregular taming.} Every compact, uniformly perfect and uniformly disconnected set $X\subset\R^3$ can be mapped onto $\cC$ by a quasiregular map of $\R^3$ whose distortion depends only on the data of $X$ \cite{FSV25}.

\item \emph{Dimension.} Julia sets of UQR maps are uniformly perfect and so have positive Hausdorff dimension \cite{FleNic11}. A wild Cantor set in $\S^n$ has Hausdorff dimension at least $n-2$, and this bound is sharp, see \cite[Section 1]{Rushing}. So wild Cantor Julia sets have dimension at least $n-2$. For tame Cantor Julia sets there is no such restriction: in every dimension $n\geq 2$, every number in $(0,n)$ is the Hausdorff dimension of a tame Cantor Julia set of a hyperbolic UQR map \cite{NicRos26}. See Sections~\ref{s:dim2}, \ref{s:rn} and~\ref{s:realize}.
\end{enumerate}

\subsection*{What is not covered}
We restrict attention throughout to UQR maps of $\S^n$ and to Julia sets that are Cantor sets. We do not discuss the iteration of general quasiregular maps that are not uniformly quasiregular, where the theory has a different flavour, nor UQR maps whose Julia sets are of other topological types, such as Latt\`es-type maps with $J(f) = \S^n$, or maps whose Julia sets are quasispheres or quasidisks \cite{FleMac20,May97}, or trees \cite{CarGa,CJY,IV}.

\subsection*{Outline}
Section~\ref{s:dim2} reviews what is known about Cantor Julia sets of rational maps, including their geometry and dimension, and gives the proof of Theorem~\ref{thm:ternary}. Section~\ref{s:qr} introduces quasiregular and UQR maps and the elements of their Fatou--Julia theory. Section~\ref{s:rn} collects the facts about Cantor sets in $\R^n$ that we need, mainly the distinction between tame and wild Cantor sets and the notion of genus. Section~\ref{s:realize} describes how UQR maps with prescribed Cantor Julia sets are constructed, and Section~\ref{s:obstr} describes the known obstructions, metric and topological, together with the quasiregular taming theorem. Finally, Section~\ref{s:open} collects some open problems. 

\subsection*{Acknowledgements}
This survey grew out of conversations and work with many colleagues over a number of years. We are particularly grateful to Walter Bergweiler and Dan Nicks for discussions on uniformly quasiregular dynamics, and to our collaborators on the work described here, Dan Stoertz and Jang-Mei Wu. We thank Allyson Hahn for permission to use Figure~\ref{fig:antoine2}.

\subsection*{AI Declaration}
Claude (Anthropic) was used to assist with drafting and editing parts of the text, and to produce Figures~\ref{fig:antoine} and~\ref{fig:genus2}. The authors have checked all of the content and take full responsibility for it.

\section{Cantor Julia sets in dimension 2}
\label{s:dim2}

Throughout this section $f\colon\widehat{\C}\to\widehat{\C}$ is a rational map of degree $d\geq 2$. We review when the Julia set of $f$ is a Cantor set and what is known about the geometry and dimension of such Julia sets, and we then give the proof of Theorem~\ref{thm:ternary}. At the end of the section we summarize which parts of the classical theory survive in higher dimensions.

\subsection{Julia sets and the escape criterion}
\label{subsec:escape}

The \emph{Fatou set} $F(f)$ is the largest open subset of $\widehat{\mathbb{C}}$ on which the iterates $(f^m)_{m\geq 1}$ form a normal family, and the \emph{Julia set} is $J(f)=\widehat{\C}\setminus F(f)$. The Julia set is non-empty, compact and perfect, and it is \emph{completely invariant}, that is, 
\[ f^{-1}(J(f)) = J(f) = f(J(f)). \]
We refer to \cite[Chapter~III]{CarGa} for these and other basic facts in complex dynamics. Complete invariance is the only dynamical fact that will be needed in the proof of Theorem~\ref{thm:ternary}.

Suppose that $J(f)$ is a Cantor set. Then $F(f)$ is connected, so it is a single Fatou component which $f$ maps onto itself with degree $d\ge 2$, and the classification of periodic Fatou components shows that $F(f)$ is the basin of an attracting or parabolic fixed point of $f$. For a polynomial that fixed point is $\infty$. Writing
\[ BO(f) =\{z\in\mathbb{C} : (f^m(z))_{m\ge 1} \text{ is bounded}\} \]
for the \emph{bounded orbit set} of a polynomial $f$, we have $J(f)=\partial BO(f)$, and $J(f)=BO(f)$ whenever $J(f)$ is a Cantor set. Note that the bounded orbit set is often called the \emph{filled Julia set} in the literature and denoted by $K_f$, but we will reserve $K$ for the dilatation of quasiregular maps.

\begin{thm}[Fatou, Julia, see {\cite[Theorems~III.4.1 and III.4.2]{CarGa}}]
\label{thm:FJ}
Let $f$ be a polynomial of degree $d\geq 2$.
\begin{enumerate}[(i)]
\item $J(f)$ is connected if and only if $BO(f)$ contains every critical point of $f$.
\item If $BO(f)$ contains no critical point of $f$, then $J(f)$ is a Cantor set.
\end{enumerate}
\end{thm}

A quadratic polynomial $z^2+c$ has only one critical point in $\C$, so Theorem~\ref{thm:FJ} gives the following dichotomy: $J(z^2+c)$ is connected if $c$ lies in the Mandelbrot set $\mathcal{M}$ and is a Cantor set otherwise.

There is a version of Theorem~\ref{thm:FJ}(ii) for rational maps. If all critical points of $f$ lie in the immediate basin of an attracting fixed point, then $J(f)$ is a Cantor set, see \cite[Section 9.8]{Bea91}. By a result of Milnor \cite[Lemma 8.2]{Mil93} (see also \cite{Yin92}), the Julia set of a quadratic rational map is either connected or a Cantor set, and it is a Cantor set if and only if both critical orbits converge to a common fixed point which is either attracting, or parabolic of multiplicity two with neither critical orbit landing on it. In particular, a Cantor Julia set of a quadratic rational map never contains a critical point.

Fatou conjectured that the converse of Theorem~\ref{thm:FJ}(ii) holds, that is, that a Cantor Julia set of a polynomial cannot contain a critical point. Brolin \cite{Brolin} disproved this.

\begin{thm}[Brolin {\cite[Theorem 13.8]{Brolin}}]
\label{thm:brolin}
Let $f$ be a cubic polynomial with critical points $c_1$ and $c_2$. If $f(c_1)$ is a repelling fixed point of $f$ and $c_2$ is in the escaping set, then $J(f)$ is totally disconnected.
\end{thm}

In this situation, $c_1$ is a preimage of a repelling fixed point, so $c_1 \in J(f)$, and $J(f)$ is a Cantor set containing a critical point.

\begin{example}[Brolin]\label{ex:cubic}
Let $f(z)=18(z^3-2z^2+z)=18z(z-1)^2$. The critical points of $f$ are $1/3$ and $1$. We have $f(1)=0$, and $0$ is a fixed point with $f'(0)=18$. The fixed points of $f$ are $0$ and $1\pm\sqrt{2}/6$, and $f(x)>x$ for $x>b:=1+\sqrt{2}/6$, so the critical value $f(1/3)=8/3$ escapes to $\infty$. By Theorem~\ref{thm:brolin}, $J(f)$ is a Cantor set containing the critical point $1$. In fact $J(f)\subset\R$. The restrictions of $f$ to $[0,1/3]$, $[1/3,1]$ and $[1,b]$ are monotone with images $[0,8/3]$, $[0,8/3]$ and $[0,b]$ respectively, so every point of $[0,b]$ has all three of its preimages in $[0,b]$, and $J(f)$ is the closure of the backward orbit of the repelling fixed point $b$.
\end{example}

\subsection{The Branner--Hubbard problem}\label{subsec:BH}

Once Fatou's conjecture fails, the question becomes: if some critical points of a polynomial have bounded orbits, when is the Julia set nevertheless a Cantor set? For a polynomial $f$ and $x\in BO(f)$, denote by $E_x$ the component of $BO(f)$ containing $x$. We say that $E_x$ is \emph{critical} if it contains a critical point of $f$, and \emph{periodic} if $f^m(E_x) = E_x$ for some $m\geq 1$. A periodic critical component is never a single point, because a periodic critical point is superattracting and lies in the Fatou set. So if $J(f)$ is a Cantor set, then no critical component of $BO(f)$ is periodic. Branner and Hubbard proved that for cubic polynomials this necessary condition is also sufficient.

\begin{thm}[Branner--Hubbard {\cite{BH92}}]
\label{thm:BH}
Let $f$ be a cubic polynomial with exactly one critical point in $BO(f)$. Then $J(f)$ is a Cantor set if and only if the critical component of $BO(f)$ is not periodic.
\end{thm}

Both alternatives in Theorem~\ref{thm:BH} can already be found in \cite{Brolin}. In Example~\ref{ex:cubic} the critical component is the single point $\{1\}$, which is mapped to the fixed point $0$ and is not periodic. On the other hand, Brolin showed that for $f(z)=\tfrac{3\sqrt{3}}{2}(z^3+3z^2+2z)$, which also has one escaping critical point and one critical point that is eventually mapped to a repelling fixed point, the interval $[-1,0]$ is contained in $J(f)$ and is mapped onto itself by $f$. This interval contains a critical point, so it lies in a periodic critical component, and $J(f)$ is not totally disconnected. Brolin also proved that a cubic polynomial with one critical point in $J(f)$ and one escaping critical point always has infinitely many components of $J(f)$ which are points \cite[Theorem~13.7]{Brolin}.

Branner and Hubbard conjectured that the same characterization holds in every degree. This was proved by Qiu and Yin, and it also follows from work of Kozlovski and van Strien.

\begin{thm}[Qiu--Yin {\cite{QY09}}, Kozlovski--van Strien {\cite{KvS09}}]
\label{thm:QY}
Let $f$ be a polynomial of degree $d\geq 2$ and let $x\in BO(f)$. Then $E_x = \{x \}$ if and only if the forward orbit of $E_x$ contains no periodic critical component of $BO(f)$. In particular, $J(f)$ is a Cantor set if and only if no critical component of $BO(f)$ is periodic.
\end{thm}

The proof of Theorem~\ref{thm:BH} introduced the combinatorics of puzzles and tableaux, which record how the nested puzzle pieces around a point of $BO(f)$ return to the critical point, and which are used to show that the moduli of the annuli between consecutive pieces have divergent sum exactly when the critical component is not periodic. The proof of Theorem~\ref{thm:QY} by Qiu and Yin combines this framework with the nest of critical puzzle pieces constructed by Kozlovski, Shen and van Strien \cite{KSS07} and the covering lemma of Kahn and Lyubich \cite{KL09}.

For rational maps there is no bounded orbit set and no puzzle, but a good deal is still known. Zhai \cite{Zha10} extended Theorem~\ref{thm:QY} to a class of rational maps that have an attracting basin that plays the role of the escaping set for polynomials. Yin and Zhai \cite{YZ10} proved that a rational map with a Cantor Julia set carries no invariant line field on its Julia set, and consequently that a structurally stable rational map with a Cantor Julia set is hyperbolic. Peng, Yin and Zhai \cite{PYZ12} showed that every non-hyperbolic rational map with a Cantor Julia set can be approximated by hyperbolic rational maps of the same degree with Cantor Julia sets. So for rational maps with Cantor Julia sets, both the absence of invariant line fields and the density of hyperbolicity, which are conjectures for general rational maps, are theorems.

\subsection{Geometry: uniform perfectness and uniform disconnectedness}\label{subsec:geometry}

Recall from the Introduction that Julia sets of rational maps are uniformly perfect \cite{Ere,Hin,MaRo}: there are no arbitrarily thick annuli separating the Julia set. The opposite condition, that every point of the set is separated from the rest of the set by an annulus of definite thickness at every scale, was introduced by David and Semmes \cite{DSbook}.

\begin{definition}\label{def:ud}
A metric space $X$ is \emph{$c$-uniformly disconnected}, for $c\geq 1$, if for every $x\in X$ and every $r\in(0,\operatorname{diam}X)$ there exists a set $E\subset X$ containing $x$ such that $\operatorname{diam}E\le r$ and $\operatorname{dist}(E,X\setminus E)\ge r/c$.
\end{definition}

We remark that the definition we give here is equivalent to the original definition of David and Semmes. Every uniformly disconnected metric space is automatically totally disconnected. On the other hand, $\mathbb{Z}$ (with the usual Euclidean metric) is totally disconnected but not uniformly disconnected (roughly speaking, the reason is that uniform disconnectedness is a scale-invariant property and as we zoom out of $\mathbb{Z}$ we end up seeing $\R$ which is connected).

The ternary Cantor set $\cC$ is both uniformly perfect and $3$-uniformly disconnected. To see this, given $x\in\cC$ and $r\in(0,1)$, choose $m$ with $3^{-m}\leq r<3^{-m+1}$ and let $E$ be the part of $\cC$ in the interval of generation $m$ containing $x$. Remarkably, these two properties characterize $\cC$ up to a natural class of maps. Recall that a homeomorphism $h\colon X\to Y$ of metric spaces is \emph{quasisymmetric} if there is a homeomorphism $\eta\colon[0,\infty)\to[0,\infty)$ such that 
\[ |x-a|\leq t|x-b|\qquad \text{implies}\qquad |h(x)-h(a)|\leq\eta(t)|h(x)-h(b)|\] for all $x,a,b\in X$ and $t\geq 0$. Quasisymmetry can be thought of as the analogue of conformality in metric spaces.

\begin{thm}\cite[Proposition 15.11]{DSbook}\label{thm:DS} For a compact set $X\subset \R^n$ there is a quasisymmetric homeomorphism of $X$ onto $\mathcal{C}$ if and only if $X$ is uniformly perfect and uniformly disconnected.
\end{thm} 

Recall that $f$ is \emph{hyperbolic} if the closure of the forward orbits of its critical points does not meet $J(f)$. This is equivalent to the condition that $f$ is expanding on $J(f)$ with respect to a suitable conformal metric. When $J(f)$ is a Cantor set this means that $F(f)$ is the basin of an attracting fixed point and contains every critical point.

\begin{thm}[{\cite{HP12}}]
\label{thm:hyp-ud}
If $f$ is a hyperbolic rational map and $J(f)$ is totally disconnected, then $J(f)$ is uniformly disconnected. Consequently $J(f)$ is quasisymmetrically homeomorphic to $\mathcal{C}$.
\end{thm}

The reason is the usual principle of the conformal elevator. Since $J(f)$ is compact and totally disconnected, at a fixed small scale it is covered by finitely many Jordan domains with boundaries in $F(f)$. Given $x\in J(f)$ and a small radius $r$, expansion provides an iterate $f^m$ which maps the ball $B(x,r)$ to a set of definite size, injectively and with distortion bounded independently of $x$ and $r$ by Koebe's Theorem. Pulling back the Jordan domain containing $f^m(x)$ yields the set $E$ required in Definition~\ref{def:ud}.

Thus all hyperbolic Cantor Julia sets of all rational maps are the same set from the point of view of quasiconformal geometry. Hyperbolicity cannot be dropped in Theorem~\ref{thm:hyp-ud} as a uniformly disconnected subset of the plane is porous and so has Hausdorff dimension strictly less than two. We will see in the next subsection that there are Cantor Julia sets of dimension two.

\subsection{Dimension}
\label{subsec:dimension}

Since Julia sets are uniformly perfect, they have positive Hausdorff dimension \cite{JV96}. For a hyperbolic rational map much more is true. First, $\delta=\dim_H J(f)$ is the unique zero of the pressure function $t\mapsto P(-t\log|f'|)$. This is \emph{Bowen's formula}: it was proved by Bowen \cite{Bow79} for limit sets of quasi-Fuchsian groups, and by Ruelle \cite{Rue82} for conformal repellers, which include the Julia sets of hyperbolic rational maps. Ruelle also showed that $\delta$ depends real-analytically on $f$ within a hyperbolic component. Second, the $\delta$-dimensional Hausdorff measure of $J(f)$ is positive and finite, the Julia set is Ahlfors $\delta$-regular, and $\delta<2$ \cite{Sul83}. 

For the quadratic family this gives a complete picture of the dimensions of Cantor Julia sets. The function $c\mapsto\dim_H J(z^2+c)$ is real-analytic on the connected set $\C\setminus\mathcal{M}$. It tends to $0$ as $c\to\infty$, since $J(z^2+c)$ is then the attractor of two inverse branches with contraction ratio about $1/(2|c|^{1/2})$, and its supremum over $\C\setminus\mathcal{M}$ is equal to $2$ by results of Bodart and Zinsmeister \cite{BZ96} and Shishikura \cite{Shi98}. Hence
\[ \{\dim_H J(z^2+c) : c\notin\mathcal{M}\} = (0,2). \]
The same bound holds for quadratic rational maps. By the result of Milnor quoted in Subsection~\ref{subsec:escape} a Cantor Julia set in degree two contains no critical point, and its dimension is strictly less than two, see Yang \cite{Yan21}.

In degree three the situation changes. Branner and Hubbard showed that the Cantor Julia set of a cubic polynomial has zero area \cite[Theorem~5.9]{BH92}, but its dimension can be full.

\begin{thm}[Yang {\cite{Yan21}}]
\label{thm:yang}
There exist cubic polynomials whose Julia sets are Cantor sets of Hausdorff dimension two.
\end{thm}

The polynomials in Theorem~\ref{thm:yang} have a critical point in the Julia set, as they must, since a polynomial whose critical points all escape is hyperbolic. By the remark at the end of Subsection~\ref{subsec:geometry} their Julia sets are not uniformly disconnected, and so are not quasisymmetric images of $\cC$. Note also that $\dim_H\cC=\log 2/\log 3$, and that Hausdorff dimension is not a quasiconformal invariant, so there is no conflict between Theorem~\ref{thm:hyp-ud} and the fact that the dimension of a hyperbolic Cantor Julia set can be any number in $(0,2)$.

\subsection{The ternary Cantor set is not a Julia set}
\label{subsec:ternary}

By Theorem~\ref{thm:hyp-ud}, the ternary Cantor set $\cC$ is a quasisymmetric image of the Julia set of $z^2+c$ for every $c\notin\mathcal{M}$. Nevertheless it is not itself a Julia set. The rational case of Theorem~\ref{thm:ternary} is a special case of a result from \cite{Fle1} which involves only the lengths of the complementary intervals of a Cantor set in the line.

Let $X\subset\R$ be a Cantor set. By a \emph{gap} of $X$ we mean a bounded component of $\R\setminus X$, and we write $\ell(G)$ for the length of a gap $G$. The \emph{ratio set} of $X$ is
\[ \mathcal{R}(X)=\left\{\frac{\ell(G)}{\ell(G')} : G,G' \text{ gaps of } X\right\}\subset(0,\infty), \]
and we say that $X$ has \emph{discrete gap ratios} if
\begin{equation}
\label{eq:discrete}
\mathcal{R}(X)\cap[a,b] \text{ is finite whenever } 0<a<b<\infty.
\end{equation}
The gaps of $\cC$ have lengths $3^{-k}$ for $k\in\N$, so $\mathcal{R}(\cC)=\{3^m:m\in\Z\}$ and $\cC$ has discrete gap ratios.

\begin{thm}[{\cite[Theorem 1.2]{Fle1}}]
\label{thm:gap-ratios}
Let $X\subset\R$ be a Cantor set with discrete gap ratios. Then $X$ is not the Julia set of a rational map.
\end{thm}

\begin{proof}
Suppose that $f$ is a rational map of degree $d\geq 2$ with $J(f)=X$. The rational map $z\mapsto\overline{f(\bar z)}$ agrees with $f$ on $X$, because $f(X)=X\subset\R$, and so by the Identity Theorem it agrees with $f$ everywhere. Hence $f$ maps $\R$ into $\R\cup\{\infty\}$, and $f'$ is real on $\R$ away from the poles of $f$. Moreover $f$ has no poles in $X$, since $\infty\notin X=f(X)$.

Call a gap of $X$ \emph{good} if it contains neither a pole nor a critical point of $f$. All but finitely many gaps are good. If $G=(s,t)$ is a good gap, then $f$ is strictly monotonic on $[s,t]$, and so $f(G)$ is the open interval with endpoints $f(s)$ and $f(t)$. These endpoints lie in $X$, while $f(G)$ lies in the Fatou set because $G$ does. So $f(G)$ is again a gap of $X$, and
\begin{equation}
\label{eq:quotient}
\frac{|f(t)-f(s)|}{t-s}=\frac{\ell(f(G))}{\ell(G)}\in\mathcal{R}(X).
\end{equation}

Now let $x\in X$. Since $X$ is perfect and totally disconnected, there are distinct good gaps $G_k=(s_k,t_k)$ with $s_k\to x$ and $t_k\to x$, and the difference quotients $(f(t_k)-f(s_k))/(t_k-s_k)$ converge to $f'(x)$. By \eqref{eq:quotient} their absolute values lie in $\mathcal{R}(X)$. If $f'(x)\neq 0$, then by \eqref{eq:discrete} these absolute values take only finitely many values for large $k$, hence are eventually constant, and so $|f'(x)|\in\mathcal{R}(X)$. Thus
\begin{equation}
\label{eq:derivative}
|f'(x)|\in\mathcal{R}(X)\cup\{0\}\qquad\text{for every } x\in X.
\end{equation}

Finally, choose a point $x_0\in X$ which is not a critical point of $f$, and points $x_k\in X\setminus\{x_0\}$ with $x_k\to x_0$. Then $f'(x_k)\to f'(x_0)\neq 0$, and by \eqref{eq:derivative} and \eqref{eq:discrete} the real numbers $f'(x_k)$ take only finitely many values for large $k$. So $f'(x_k)=f'(x_0)$ for all large $k$, and by the Identity Theorem $f'$ is constant. This contradicts $d\geq 2$.
\end{proof}

The proof shows that a rational map which preserves $X$ must multiply the lengths of the small gaps near a point $x\in X$ by almost exactly $|f'(x)|$, and when the possible ratios of gap lengths form a discrete set, this pins down $f'$ on $X$.

Discrete gap ratios are common among self-similar sets. Let $X$ be the attractor of similarities $\varphi_i(x)=\pm r_ix+b_i$ of $\R$, for $i=1,\dots,m$, where $m\geq 2$ and $0<r_i<1$, and suppose that the \emph{strong separation condition} holds, that is, the images of the convex hull of $X$ under $\varphi_1,\dots,\varphi_m$ are pairwise disjoint. Then $X$ is a Cantor set, and every gap of $X$ is the image, under a composition of the maps $\varphi_i$, of one of the $m-1$ gaps between these images.

\begin{prop}[{\cite[Proposition 3.1]{Fle1}}]
\label{prop:selfsimilar}
Let $X$ be as above, and suppose that there is $\mu\in(0,1)$ such that every $r_i$ is a positive integer power of $\mu$. Then $X$ has discrete gap ratios, and so $X$ is not the Julia set of a rational map. In particular, this holds for every $\lambda\in(0,1)$ for the middle-$\lambda$ Cantor set $\cC_\lambda$, the attractor of $x\mapsto rx$ and $x\mapsto rx+1-r$ with $r=(1-\lambda)/2$.
\end{prop}

Indeed, in this case every gap of $X$ has length $h\mu^k$, where $k\geq 0$ is an integer and $h$ is one of at most $m-1$ numbers, so $\mathcal{R}(X)$ is contained in a finite union of geometric progressions with ratio $\mu$. Note that $\cC=\cC_{1/3}$.

Some hypothesis on the gaps is needed, since there are Cantor sets in $\R$ which are Julia sets of rational maps. The Julia set of $z^2+c$ for real $c<-2$ is one, and the Julia set in Example~\ref{ex:cubic} is another. The proof of Theorem~\ref{thm:gap-ratios} gives a necessary condition. Without assuming \eqref{eq:discrete}, the argument shows that $|f'(x)|$ lies in the closure of $\mathcal{R}(X)\cup\{0\}$ for every $x\in X$. Since $f'$ is injective near any point of $X$ at which $f''$ does not vanish, it follows that if a Cantor set $X\subset\R$ is the Julia set of a rational map, then the closure of $\mathcal{R}(X)$ is uncountable \cite[Remark 2.4]{Fle1}. On the other hand, if $X$ is a self-similar set as above and $\log r_i/\log r_j$ is irrational for some $i\neq j$, then $\mathcal{R}(X)$ is dense in $(0,\infty)$ and the method gives no information. We return to this in Section~\ref{s:open}.

We end by returning to the remark with which this subsection began. A self-similar set $X$ as in Proposition~\ref{prop:selfsimilar} is uniformly perfect and uniformly disconnected, by the argument given for $\cC$ in Subsection~\ref{subsec:geometry} with minor changes. By Theorems~\ref{thm:DS} and~\ref{thm:hyp-ud}, it is therefore a quasisymmetric image of $J(z^2+c)$ for every $c\notin\mathcal{M}$, exactly as $\cC$ is. So none of these sets can be told apart from the Julia sets of hyperbolic rational maps by its quasisymmetric geometry, and we take this up again in Subsection~\ref{subsec:tame-julia}.

\subsection{What survives in higher dimensions}
\label{subsec:survives}

For the reader who wishes to keep score, here is how the results of this section fare for UQR maps of $\S^n$, $n\geq 3$.

\begin{itemize}
\item \emph{Complete invariance and uniform perfectness survive.} The Julia set of a UQR map is defined by normality exactly as above, it is completely invariant, and it is uniformly perfect \cite{FleNic11}; see Section~\ref{s:qr}.
\item \emph{Uniform disconnectedness of hyperbolic Cantor Julia sets survives} \cite{FV}, and in two dimensions, uniform disconnectedness and uniform perfectness classify Cantor Julia sets of hyperbolic UQR maps.
\item \emph{The escape criterion survives as a method of construction.} The UQR maps with Cantor Julia sets described in Section~\ref{s:realize} are all built so that the whole branch set lies in the basin of an attracting fixed point. For maps of polynomial type the analogy is exact: in every dimension $n\geq 3$ there are UQR maps of polynomial type whose whole branch set escapes to $\infty$ and whose Julia set is a Cantor set \cite{Nic26}.
\item \emph{Nothing is known in the direction of Theorems~\ref{thm:BH} and~\ref{thm:QY}.} We do not know of a single UQR map of $\S^n$, $n\ge 3$, whose Julia set is a Cantor set meeting the branch set, nor of any criterion in the spirit of Branner and Hubbard, see Section~\ref{s:open}.
\item \emph{The dimension theory changes character.} Positivity of the dimension survives, and wildness forces a lower bound which has no planar analogue (Section~\ref{s:rn}). For tame Cantor Julia sets of hyperbolic UQR maps the Hausdorff and packing dimensions can be prescribed independently, see Theorem~\ref{thm:NR}. There is no Bowen formula, and it is not known which dimensions occur for wild Cantor Julia sets, see Section~\ref{s:open}.
\item \emph{Conformal rigidity does not survive, even in dimension two.} Theorem~\ref{thm:ternary} is a statement about holomorphic maps, and Theorem~\ref{thm:UQR2dim} shows that it fails for UQR maps of $\S^2$. We know of no result for UQR maps in any dimension that excludes a Cantor set as a Julia set on grounds other than the metric and topological ones described in Section~\ref{s:obstr}.
\end{itemize}

\section{Quasiregular maps, UQR maps, and UQR dynamics}
\label{s:qr}

As we saw in the Introduction, canonical examples of Cantor sets such as the standard ternary Cantor set need not be Julia sets of holomorphic maps. In dimension $n\geq 3$ there is a more basic problem, which is that there are too few conformal maps to iterate. By Liouville's Rigidity Theorem, every conformal map of a domain $\Omega\subset\R^n$, $n\geq 3$, is the restriction of a M\"obius transformation. See \cite[\textsection29]{Geh62} for a proof with minimal assumptions. Quasiregular maps are the substitute for holomorphic maps in higher dimensions. Roughly speaking, while holomorphic functions map infinitesimal disks to infinitesimal disks, quasiregular maps map infinitesimal balls to infinitesimal ellipsoids of bounded eccentricity. The standard reference is Rickman's monograph \cite{Rickman}.

\subsection{Quasiregular maps}
\label{subsec:qr}

\begin{definition}
\label{def:qr}
Let $\Omega\subset\R^n$ be a domain, where $n\geq 2$. A continuous map $f\colon\Omega\to\R^n$ is \emph{quasiregular} if it is in the Sobolev class $W^{1,n}_{\loc}(\Omega)$ and there exists $K\geq 1$ such that
\begin{equation}
\label{eq:KO}
|Df(x)|^n\leq K J_f(x) \qquad\text{for a.e. } x\in\Omega,
\end{equation}
where $|Df(x)|=\max_{|v|=1}|Df(x)v|$ is the operator norm of the derivative and $J_f(x)$ is the Jacobian of $f$ at $x$. The smallest $K$ for which \eqref{eq:KO} holds is the \emph{outer dilatation} $K_O(f)$. If $f$ is quasiregular, then there is also $K'\geq 1$ such that
\begin{equation}
\label{eq:KI}
J_f(x)\leq K'\min_{|v|=1}|Df(x)v|^n \qquad\text{for a.e. } x\in\Omega,
\end{equation}
and the smallest such $K'$ is the \emph{inner dilatation} $K_I(f)$. The \emph{maximal dilatation} of $f$ is $K(f)=\max\{K_O(f),K_I(f)\}$, and $f$ is called \emph{$K$-quasiregular} if $K(f)\leq K$.
\end{definition}

The definition extends to maps $f\colon\S^n\to\S^n$ by composing with M\"obius maps that move $x$ and $f(x)$ away from $\infty$. An injective quasiregular map is called \emph{quasiconformal}. We record the basic facts that we need, see \cite[Chapters I and II]{Rickman}.
\begin{itemize}
\item A $1$-quasiregular map is holomorphic if $n=2$, and is constant or the restriction of a M\"obius transformation if $n\geq 3$, by Liouville's theorem.
\item A non-constant quasiregular map is open and discrete (Reshetnyak's theorem). In particular a non-constant quasiregular map $f\colon\S^n\to\S^n$ is a branched cover and has a degree $\deg f\geq 1$.
\item If $f$ and $g$ are quasiregular, then so is $g\circ f$, wherever it is defined, and
\begin{equation}
\label{eq:Kcomp}
K(g\circ f)\leq K(g)K(f).
\end{equation}
\end{itemize}

The \emph{branch set} $\mathcal{B}(f)$ of a quasiregular map $f$ is the set of points at which $f$ is not a local homeomorphism. It plays the role of the set of critical points of a holomorphic map, with one important difference. The branch set of a non-constant quasiregular map is closed and has topological dimension at most $n-2$, but when $n\geq 3$ it has no isolated points. Indeed, if $x_0$ were an isolated point of $\mathcal{B}(f)$, then $f$ would restrict to a covering map from a connected punctured neighbourhood of $x_0$ onto a punctured ball centred at $f(x_0)$. When $n\geq 3$ a punctured ball is simply connected, and a connected covering space of a simply connected space has only one sheet. So $f$ would be injective near $x_0$, which is a contradiction. Moreover, a local homeomorphism of $\S^n$ onto itself is a covering map and hence a homeomorphism. So for a quasiregular map $f\colon\S^n\to\S^n$ with $\deg f\geq 2$ and $n\geq 3$, the branch set is always a non-empty closed set without isolated points.

\begin{example}
\label{ex:winding}
In dimension two, Stoilow's Factorization Theorem \cite{Stoilow} states that every quasiregular map $f\colon\Omega\to\R^2$ is of the form $f=g\circ h$ with $h\colon\Omega\to\Omega'$ quasiconformal and $g\colon\Omega'\to\R^2$ holomorphic. In light of Liouville's theorem, there is no such factorization in dimension $n\geq 3$. The simplest quasiregular map with branching in $\R^n$, $n\geq 3$, is the \emph{winding map}, which in cylindrical coordinates is given by
\[ (r,\theta,x_3,\dots,x_n)\mapsto(r,d\theta,x_3,\dots,x_n) \]
for an integer $d\geq 2$. Its branch set is the $(n-2)$-dimensional subspace $\{x_1=x_2=0\}$. A more interesting example is the \emph{Zorich map} $Z\colon\R^n\to\R^n\setminus\{0\}$ \cite{Zor67}, a quasiregular analogue of the exponential function which is periodic in $n-1$ directions and whose branch set is a family of $(n-2)$-dimensional planes.
\end{example}

The tool that makes a Fatou--Julia theory possible is a version of Montel's theorem. By Rickman's Picard theorem \cite[Theorem IV.2.1]{Rickman} there is a number $q=q(n,K)$ such that a $K$-quasiregular map $\R^n\to\S^n$ which omits $q$ points of $\S^n$ is constant, and Miniowitz \cite{Min82} deduced from this, via a version of Zalcman's lemma, that a family of $K$-quasiregular maps from a domain $U$ into $\S^n$, all of which omit the same $q$ points, is normal. Note that $K$ must be the same for all members of the family.

Before we move on, we make one more definition that will be of use later. A map $h:\Omega \to \Omega'$ between domains of $\R^n$ (or $\S^n$) is of \emph{bounded length distortion} (abbreviated BLD) if it is sense-preserving, discrete and open, and there is $L\geq 1$ such that
\[ \ell(\gamma)/L\leq\ell(h\circ\gamma)\leq L\,\ell(\gamma) \]
for every path $\gamma$, where $\ell$ denotes length. BLD maps are quasiregular \cite{MV88},  and a piecewise linear branched cover between compact polyhedra is BLD. Roughly speaking, BLD maps are to bi-Lipschitz maps, what quasiregular maps are to quasiconformal maps.

\subsection{Uniformly quasiregular maps}
\label{subsec:uqr}

In view of \eqref{eq:Kcomp} the iterates $f^m$ of a $K$-quasiregular map $f\colon\S^n\to\S^n$ are quasiregular, but the only bound available in general is $K(f^m)\leq K^m$. So the iterates of $f$ need not form a family to which Miniowitz's theorem applies, and this is the obstacle to a theory of quasiregular dynamics. For holomorphic maps the problem does not arise, since a composition of $1$-quasiregular maps is $1$-quasiregular. The following class of maps was introduced by Iwaniec and Martin \cite{IM96} precisely in order to avoid it.

\begin{definition}
\label{def:uqr}
A quasiregular map $f\colon\S^n\to\S^n$, $n\geq 2$, is \emph{uniformly quasiregular} (abbreviated UQR) if there exists $K\geq 1$ such that for every $m\in\N$ the iterate $f^m$ is $K$-quasiregular.
\end{definition}

A quasiconformal conjugate $h^{-1}\circ g\circ h$ of a rational map $g$ is UQR, because its $m$-th iterate is $h^{-1}\circ g^m\circ h$. In dimension two there are no other examples.

\begin{thm}[Sullivan, Tukia; see {\cite[\textsection 2.2]{MP}}]
\label{thm:sullivan-tukia}
A map $f\colon\S^2\to\S^2$ is UQR if and only if there exist a quasiconformal map $h\colon\S^2\to\S^2$ and a rational map $g$ such that $f=h^{-1}\circ g\circ h$.
\end{thm}

The proof goes back to Sullivan \cite{Sul81} and Tukia \cite{Tuk80} in the setting of quasiconformal groups, see also \cite{Hin96}. 

Suppose that $f$ is $K$-UQR. For almost every $x$, consider the ellipses centred at $x$ obtained by transporting the round conformal structure along the dynamics: for $k,m\geq 0$ and $y$ with $f^k(y)=f^m(x)$, push the round structure at $y$ forward by $Df^k(y)$ and pull the result back by $Df^m(x)$. Since every iterate of $f$ is $K$-quasiregular, the eccentricities of these ellipses are bounded in terms of $K$, and by construction the family at $x$ is the pull-back under $Df(x)$ of the family at $f(x)$. Choosing the centre of this bounded family in the hyperbolic metric on the space of ellipses gives a single ellipse at $x$. The field of ellipses $\mu$ obtained in this way is measurable, has bounded eccentricity and is invariant under $f$. By the Measurable Riemann Mapping Theorem there is a quasiconformal map $h$ of $\S^2$ which carries $\mu$ to the round structure, and then $h\circ f\circ h^{-1}$ is $1$-quasiregular, that is, a rational map.

The first half of this argument works in every dimension: every UQR map of $\S^n$ preserves a bounded measurable conformal structure \cite{IM96}, and in this sense UQR maps are the rational maps of measurable conformal structures. The second half does not. There is no Measurable Riemann Mapping Theorem in dimension $n\geq 3$, and indeed a UQR map of $\S^n$ with non-empty branch set cannot be quasiconformally conjugate to a conformal map, since the conformal maps are M\"obius. So for $n\geq 3$ the UQR maps are a genuinely new class of dynamical systems, and it is not a priori obvious that there are any with $\deg f\geq 2$. The first examples were constructed by Iwaniec and Martin.

\begin{example}[The conformal trap {\cite{IM96}}, {\cite[Chapter 21]{IM}}]
\label{ex:trap}
Iwaniec and Martin showed that for every $n\geq 2$ there are UQR maps of $\S^n$ of degree at least two. Their maps are obtained by modifying a given quasiregular map so that it is conformal on a neighbourhood of a compact, forward invariant set and on a forward invariant neighbourhood of an attracting fixed point, the \emph{trap}, and so that the remaining part of the sphere, where the map has distortion, is mapped into the trap. Every orbit then meets the region of distortion at most once, and so the map is UQR. The Julia sets of these maps are tame Cantor sets. All the constructions in Section~\ref{s:realize} are elaborations of this idea. See Theorem \ref{thm:cantor}.
\end{example}

\begin{example}[Power maps {\cite{May97}}]
\label{ex:power}
Let $Z$ be a Zorich map as in Example~\ref{ex:winding}, normalized so that it maps the hyperplane $\{x_n=0\}$ onto the unit sphere. Mayer showed that for every integer $d\geq 2$ there is a map $f_d\colon\S^n\to\S^n$ of degree $d^{n-1}$ such that
\[ f_d\circ Z=Z\circ A_d, \qquad\text{where } A_d(x)=dx. \]
Since $f_d^m\circ Z=Z\circ A_d^m$ and $A_d^m$ is conformal, every iterate of $f_d$ has dilatation at most $K(Z)^2$, so $f_d$ is UQR. The points $0$ and $\infty$ are fixed points whose basins are the unit ball and its exterior, and the Julia set of $f_d$ is the unit sphere $\S^{n-1}$. The map $f_d$ is the analogue of $z\mapsto z^d$, and it is used in Section~\ref{s:realize} to define UQR maps near $\infty$. In the same way Mayer obtained UQR analogues of Chebyshev polynomials and of Latt\`es maps, the former with Julia set an $(n-1)$-dimensional ``disk" in $\R^n$, and the latter with Julia set $\S^n$.
\end{example}

We also mention that by a theorem of Martin and Peltonen \cite{MP}, every quasiregular map of $\S^n$ can be written as $\varphi\circ f$, where $f$ is UQR and $\varphi$ is quasiconformal. So UQR maps have no special branching behaviour: every branch set of a quasiregular map of $\S^n$ is the branch set of a UQR map.

\subsection{Fatou and Julia sets}
\label{subsec:FJ}

Let $f\colon\S^n\to\S^n$ be a UQR map with $\deg f\geq 2$. Exactly as for rational maps, the \emph{Fatou set} $F(f)$ is the set of points $x\in\S^n$ which have a neighbourhood $U$ such that the family $\{f^m|_U:m\in\N\}$ is normal, and the \emph{Julia set} is $J(f)=\S^n\setminus F(f)$ \cite{IM96}. Since all the iterates of $f$ are $K$-quasiregular for the same $K$, Miniowitz's theorem applies to them, and the first steps of the classical theory go through with little change. We refer to \cite{Berg}, \cite{HMM04} and \cite[Chapter 21]{IM} for introductions to UQR dynamics.

\begin{prop}
\label{prop:julia-basic}
Let $f\colon\S^n\to\S^n$ be a UQR map with $\deg f\geq 2$.
\begin{enumerate}[(i)]
\item $J(f)$ is non-empty, closed and perfect.
\item $J(f)$ is completely invariant, that is, $f^{-1}(J(f))=J(f)=f(J(f))$.
\item $J(f^m)=J(f)$ for every $m\geq 1$.
\item If $U$ is an open set meeting $J(f)$, then $\bigcup_{m\geq 0}f^m(U)$ omits at most finitely many points of $\S^n$, and none of $J(f)$. In particular, $J(f)$ is the closure of the backward orbit of each of its points, and either $J(f)=\S^n$ or $J(f)$ has empty interior.
\item $J(f)$ is uniformly perfect.
\end{enumerate}
\end{prop}

Parts (i) to (iv) can be found in \cite{IM96,HMM04,Berg}, see also \cite[Proposition 2.1]{FV}. Part (v) is due to the first author and Nicks \cite{FleNic11}. It follows from (v) that Julia sets of UQR maps have positive Hausdorff dimension \cite{JV96}, with a lower bound which depends only on $n$ and the constant of uniform perfectness. So the Julia set of a UQR map is never smaller than a Cantor set, exactly as in the Introduction.

The local theory at fixed points requires more care, because a UQR map need not be differentiable at a fixed point, and so there is no multiplier. Hinkkanen, Martin and Mayer \cite{HMM04} showed that a UQR map which is locally injective at a fixed point $x_0$ is bi-Lipschitz near $x_0$, and defined the \emph{generalized derivatives} of $f$ at $x_0$ to be the limits of the rescaled maps $x\mapsto(f(x_0+\rho_kx)-f(x_0))/\rho_k$ as $\rho_k\to 0$. These are uniformly quasiconformal maps of $\R^n$ fixing $0$, and $x_0$ is called \emph{repelling}, \emph{attracting} or \emph{neutral} according to whether they are all loxodromic repelling, all loxodromic attracting, or all elliptic. A fixed point at which $f$ is not locally injective is called \emph{superattracting}. As one expects, attracting and superattracting fixed points lie in $F(f)$ and repelling fixed points lie in $J(f)$, and at a repelling fixed point $f$ can be linearized, that is, there is a quasiregular map $L\colon\R^n\to\R^n$ with $L(0)=x_0$ which semiconjugates a generalized derivative of $f$ at $x_0$ to $f$ \cite[Theorem 6.3]{HMM04}. The same definitions apply to periodic points.

For rational maps the Julia set is the closure of the set of repelling periodic points. For UQR maps only part of this is known in general.

\begin{thm}[{\cite{Sie04,Sie06}}, {\cite[Theorem 1.1]{FleSto21}}]
\label{thm:periodic} 
Let $f\colon\S^n\to\S^n$ be a UQR map with $\deg f\geq 2$.
\begin{enumerate}[(i)]
\item $J(f)$ is contained in the closure of the set of periodic points of $f$.
\item If $f^{-1}(\infty)=\{\infty\}$ and $J(f)$ is a Cantor set, then every periodic point of $f$ in $\R^n$ lies in $J(f)$ and is repelling. In particular the repelling periodic points are dense in $J(f)$.
\end{enumerate}
\end{thm}

Maps satisfying the hypotheses of (ii) exist in every dimension $n\geq 3$ \cite{Nic26}. Part (i) is due to Siebert. It is not known whether the repelling periodic points are dense in $J(f)$ for every UQR map $f$. Part (ii), due to the first author and Stoertz, says that they are in the case of interest to us. That the periodic points in $\R^n$ lie in $J(f)$ is not hard to see. When $J(f)$ is a Cantor set, $F(f)$ is connected, and so every point of $F(f)$ is attracted to $\infty$. The content of (ii) is that none of these periodic points is neutral. By contrast, a rational map with a Cantor Julia set may have a parabolic fixed point in its Julia set, see Subsection~\ref{subsec:escape}.

\subsection{Polynomial type and hyperbolicity}
\label{subsec:hyp}

A UQR map $f\colon\S^n\to\S^n$ with $f^{-1}(\infty)=\{\infty\}$, or equivalently a UQR map $f\colon\R^n\to\R^n$ such that $f(x)\to\infty$ as $x\to\infty$, is said to be of \emph{polynomial type}. If $\deg f\geq 2$ then $\infty$ is a superattracting fixed point, and as for polynomials we define the \emph{escaping set}
\[ I(f)=\{x\in\R^n: f^m(x)\to\infty \text{ as } m\to\infty\} \]
and the bounded orbit set $BO(f)$. For UQR maps of polynomial type, $I(f)$ is a connected open set, $BO(f)=\R^n\setminus I(f)$, and
\[ J(f)=\partial I(f)=\partial BO(f), \]
see \cite{FleNic11b}. 
The power maps of Example~\ref{ex:power} are of polynomial type, but their Julia sets are spheres, while the maps obtained from the conformal trap in Example~\ref{ex:trap} have Cantor Julia sets but need not be of polynomial type. UQR maps of polynomial type with Cantor Julia sets were first constructed in dimension three \cite{FlWu} and in dimension four \cite{PW2}. Nicks \cite{Nic26} showed that they exist in every dimension: for each $n\geq 3$ there is a hyperbolic UQR map of $\R^n$ of polynomial type whose Julia set is a tame Cantor set, see Section~\ref{s:realize}.

For a rational map, the behaviour of the critical points governs the global dynamics, and the best behaved maps are the hyperbolic ones, for which the critical orbits stay away from the Julia set. The definition carries over to UQR maps with the branch set in place of the set of critical points.

\begin{definition}
\label{def:hyperbolic}
Let $f\colon\S^n\to\S^n$ be a UQR map with $\deg f\geq 2$. The \emph{post-branch set} of $f$ is
\[ \mathcal{P}(f)=\overline{\bigcup_{m\geq 0}f^m(\mathcal{B}(f))}, \]
and $f$ is \emph{hyperbolic} if $J(f)\cap\mathcal{P}(f)=\emptyset$.
\end{definition}

For $n=2$ this agrees with the definition in Subsection~\ref{subsec:geometry}, and by Theorem~\ref{thm:sullivan-tukia} a UQR map of $\S^2$ is hyperbolic if and only if it is a quasiconformal conjugate of a hyperbolic rational map. For $n\geq 3$ hyperbolicity is a stronger requirement than one might expect, because the branch set is a closed set without isolated points which has to be kept away from the Julia set. For instance, the power maps $f_d$ of Example~\ref{ex:power} are not hyperbolic when $n\geq 3$, although $z\mapsto z^d$ is: the branch set of $f_d$ is a union of rays from $0$ to $\infty$, and these cross the Julia set $\S^{n-1}$. The maps of \cite{Nic26} are obtained by modifying $f_2$ inside a ball, and they are hyperbolic. Moreover, the maps obtained from the conformal trap are hyperbolic, as are the maps in all of the theorems of Section~\ref{s:realize} in which hyperbolicity is asserted, which is all of them except Theorem~\ref{thm:PW}.

\begin{prop}[{\cite[Section 3]{FV}}]
\label{prop:hyperbolic}
Let $f\colon\S^n\to\S^n$ be a hyperbolic UQR map.
\begin{enumerate}[(i)]
\item There is $r>0$ such that $f$ is injective on $B(x,r)$ for every $x\in J(f)$.
\item If $J(f)$ is a Cantor set, then $F(f)$ is the basin of an attracting or superattracting fixed point of $f$, and it contains $\mathcal{B}(f)$.
\end{enumerate}
\end{prop}

Part (i) is \cite[Lemma 3.3]{FV}. For part (ii), when $J(f)$ is a Cantor set the Fatou set is connected, and it is shown in \cite[proof of Lemma 3.4]{FV} that $F(f)$ is then either the basin of an attracting or superattracting fixed point, or a parabolic basin, in which every orbit converges to a fixed point in $J(f)$. Since $f$ is hyperbolic, the non-empty set $\mathcal{B}(f)$ is contained in $F(f)$, and in the second case the orbits of its points would accumulate at a point of $J(f)\cap\mathcal{P}(f)$. So the second case does not occur. Thus a hyperbolic UQR map with a Cantor Julia set looks, from the point of view of its Fatou set, like a polynomial all of whose critical points escape, and Proposition~\ref{prop:hyperbolic}(i) says that it is injective at a definite scale near its Julia set. This is the setting of the higher-dimensional version of Theorem~\ref{thm:hyp-ud}, and of almost everything in Sections~\ref{s:realize} and~\ref{s:obstr}.

\section{Wild Cantor sets}
\label{s:rn}

In this section we collect the facts about Cantor sets in $\R^n$ that are needed in the rest of the survey: the distinction between tame and wild Cantor sets, the genus of a Cantor set in $\R^3$, and what wildness implies for Hausdorff dimension. We make no attempt at completeness. For more on the topology we refer to \cite{Moisebook,RushingBook} and to the problem list \cite{GR07}. 

\subsection{Tame and wild Cantor sets}
\label{subsec:tame}

Two sets $X,Y\subset\R^n$ are \emph{equivalently embedded} if there is a homeomorphism $h\colon\R^n\to\R^n$ with $h(X)=Y$. We regard the standard ternary Cantor set $\cC$ as a subset of the $x_1$-axis in $\R^n$. A Cantor set $X\subset\R^n$ is called \emph{tame} if it is equivalently embedded to $\cC$, and \emph{wild} otherwise. The same definitions apply in $\S^n$, and since a Cantor set can be moved off $\infty$ nothing changes. It is easy to see that every Cantor set in $\R$ is tame, and every Cantor set in $\R^2$ is tame by \cite[Chapter 13]{Moisebook}. So wild Cantor sets can only exist in dimension three and above.

\begin{figure}
    \centering
\includegraphics[width=\textwidth]{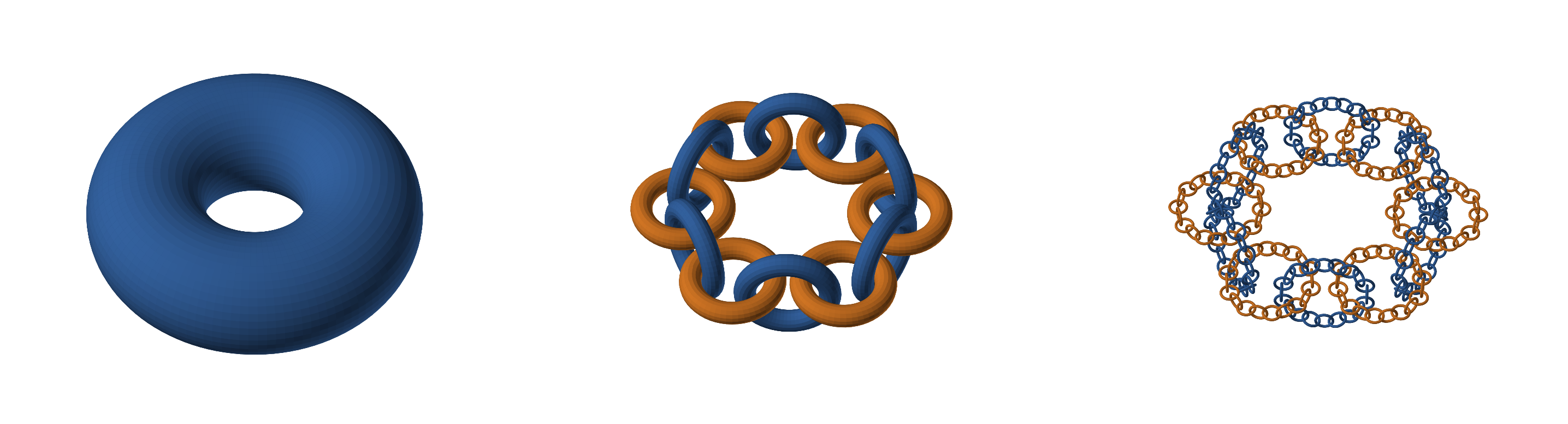}
\caption{The first (left), second (middle), and third (right) stages in the construction of Antoine's necklace $\mathcal{A}$. Credit: Claude (Anthropic).}
\label{fig:antoine}
\end{figure}

The first wild Cantor set was constructed by Antoine \cite{Antoine}. Start with a solid torus $T_0\subset\R^3$. In the interior of $T_0$ place a closed chain of $m$ pairwise disjoint solid tori, each one linked with its two neighbours like the links of a necklace, so that the chain winds once around $T_0$. Let $M_1$ be the union of these $m$ tori. In each of them place a chain of smaller linked solid tori in the same way, and let $M_2$ be the union of all of these. Continuing in this manner, and making sure that the diameters of the tori of generation $i$ tend to $0$ as $i\to\infty$, we obtain a decreasing sequence of compact sets $M_i$, and
\[ \mathcal{A}=\bigcap_{i\geq 1}M_i \]
is a Cantor set, called \emph{Antoine's necklace}. See Figure~\ref{fig:antoine}.

Antoine showed that a loop in $\R^3\setminus T_0$ which passes once through the hole of $T_0$ is not contractible in $\R^3\setminus\mathcal{A}$. Informally, the loop cannot be pulled across $\mathcal{A}$, because at every stage of the construction it would be caught by the chain. On the other hand, the complement of $\cC$ in $\R^3$ is simply connected, and the fundamental group of the complement is the same for equivalently embedded sets. So $\mathcal{A}$ is wild.

The construction can be carried out with similarities. If $m$ is large enough, there are similarities $\varphi_1,\dots,\varphi_m$ of $\R^3$ such that the tori $\varphi_1(T_0),\dots,\varphi_m(T_0)$ form a chain in the interior of $T_0$ as above \cite{Zel05b}. Using the tori $\varphi_{i_1}\circ\dots\circ\varphi_{i_k}(T_0)$ at generation $k$, we obtain an Antoine's necklace which satisfies
\[ \mathcal{A}=\varphi_1(\mathcal{A})\cup\dots\cup\varphi_m(\mathcal{A}), \]
that is, $\mathcal{A}$ is a self-similar set, the attractor of the iterated function system $\{\varphi_1,\dots,\varphi_m\}$. This is the form of Antoine's necklace that is realized as a Julia set in \cite{FlWu}, see Section~\ref{s:realize}. A self-similar Antoine's necklace is uniformly perfect and uniformly disconnected, and so by Theorem~\ref{thm:DS} it is a quasisymmetric image of $\cC$. Thus wildness is invisible to the intrinsic metric geometry of a Cantor set. Instead it is a property of the embedding.

We mention three further facts, without proof.
\begin{itemize}
\item \emph{Wild Cantor sets exist in every dimension $n\geq 3$.} This is due to Blankinship \cite{Blankinship}, who generalized Antoine's construction using products of a disk with an $(n-2)$-dimensional torus in place of solid tori.
\item \emph{Wildness depends on the ambient dimension.} It follows from a theorem of Klee \cite[Theorem 2.5.1]{RushingBook} that if $X\subset\R^n$ is any Cantor set, then $X\times\{0\}$ is a tame Cantor set in $\R^{n+1}$. This is the reason for the increase in dimension in the realization theorem of \cite{FV} stated in the Introduction.
\item \emph{There are many wild Cantor sets, even among Antoine's necklaces.} By a theorem of Sher \cite{Sher68}, two Antoine's necklaces are equivalently embedded only if their defining chains of tori are equivalent at every stage. In particular, varying the number of tori used at each stage gives uncountably many Antoine's necklaces, no two of which are equivalently embedded. Wildness is also not always detected by the fundamental group. There are wild Cantor sets in $\R^3$ whose complement is simply connected \cite{DO74}. 
\end{itemize}

\subsection{Defining sequences and genus}
\label{subsec:genus}

For Cantor sets in $\R^3$, \v{Z}eljko \cite{Z1} introduced a notion of genus which measures how wild a Cantor set is. The definition is modelled on Antoine's construction, with the solid tori replaced by handlebodies.

For $g\geq 0$, the standard handlebody of genus $g$ is
\[ \mathcal{S}_g=\Bigl([0,2g+1]\times[-2,2]\setminus\bigcup_{i=1}^{g}(2i-1,2i)\times(-1,1)\Bigr)\times[-1,1]\subset\R^3, \]
a thickened rectangle with $g$ holes. A \emph{handlebody of genus $g$} is a polyhedron $M\subset\R^3$ which is homeomorphic to $\mathcal{S}_g$.
The handlebodies $\mathcal{S}_g$, $g\geq 0$, are pairwise non-homeomorphic, so the genus $g(M)$ of a handlebody is well defined. A handlebody of genus $0$ is a $3$-cell, and a handlebody of genus $1$ is a solid torus, which may be knotted. If $M=M^1\cup\dots\cup M^k$ is a union of pairwise disjoint handlebodies, we set
\[ g(M)=\max_{j=1,\dots,k}g(M^j). \]

\begin{definition}
\label{def:defseq}
A \emph{defining sequence} for a Cantor set $X\subset\R^3$ is a sequence $(M_i)_{i\in\N}$ of subsets of $\R^3$ such that
\begin{enumerate}[(i)]
\item each $M_i$ is a finite union of pairwise disjoint handlebodies,
\item $M_{i+1}$ is contained in the interior of $M_i$ for each $i$, and
\item $X=\bigcap_{i\in\N}M_i$.
\end{enumerate}
We denote the set of all defining sequences for $X$ by $\mathcal{D}(X)$.
\end{definition}

The sets $M_i$ in the construction of Antoine's necklace form a defining sequence, all of whose components are solid tori.

\begin{thm}[Armentrout {\cite[Theorem 8]{Ar}}]
\label{thm:Armentrout}
Every Cantor set in $\R^3$ has a defining sequence.
\end{thm}

Defining sequences are far from unique. For example, the ternary Cantor set $\cC$ has a defining sequence consisting of $3$-cells, namely small neighbourhoods of the intervals in the usual construction, but it also has a defining sequence consisting of solid tori, obtained by drilling a hole through each of these cells away from $\cC$. In general, handles can always be added to a defining sequence, and the genus of a Cantor set records the simplest handlebodies with which it can be built.

\begin{definition}[{\cite[Section 2]{Z1}}]
\label{def:genus}
Let $X\subset\R^3$ be a Cantor set. The \emph{genus} of $X$ is
\[ g(X)=\inf_{(M_i)\in\mathcal{D}(X)}\,\sup_{i\in\N}\,g(M_i)\in\N\cup\{0,\infty\}. \]
For $x\in X$, the \emph{local genus} of $X$ at $x$ is
\[ g_x(X)=\inf_{(M_i)\in\mathcal{D}(X)}\,\sup_{i\in\N}\,g(M_i^x), \]
where $M_i^x$ is the component of $M_i$ which contains $x$.
\end{definition}

It is clear that $g_x(X)\leq g(X)$ for every $x\in X$, and that the genus and the local genus are invariant under homeomorphisms of $\R^3$. If $h$ is such a homeomorphism, then $g(h(X))=g(X)$ and $g_{h(x)}(h(X))=g_x(X)$. So Cantor sets of different genus are not equivalently embedded. For the applications to dynamics the important point is that the local genus is, as the name suggests, a local invariant.

\begin{lem}[{\cite[Lemma 6.2]{FSV25}}]
\label{lem:local-genus}
Let $X,Y\subset\R^3$ be Cantor sets, let $x\in X$ and $y\in Y$, and suppose that there is a homeomorphism $h$ from a neighbourhood $U$ of $x$ onto a neighbourhood $V$ of $y$ such that $h(x)=y$ and $h(X\cap U)=Y\cap V$. Then $g_x(X)=g_y(Y)$.
\end{lem}

Since a hyperbolic UQR map is injective near each point of its Julia set by Proposition~\ref{prop:hyperbolic}(i), and the Julia set is completely invariant, Lemma~\ref{lem:local-genus} shows that the local genus of a Cantor Julia set in $\S^3$ is the same at $x$ and at $f(x)$. This is the source of the topological obstructions in Section~\ref{s:obstr}.

In practice, an upper bound for the genus is obtained by exhibiting a defining sequence, and the difficulty is always to prove a lower bound, which is a statement about all defining sequences. We now give the examples that will concern us.

\begin{example}[Tame Cantor sets]
\label{ex:tame}
By theorems of Bing \cite{Bing} and Osborne \cite{Osborne}, the following are equivalent for a Cantor set $X\subset\R^3$:
\begin{enumerate}[(i)]
\item $X$ is tame,
\item $g(X)=0$,
\item $g_x(X)=0$ for every $x\in X$.
\end{enumerate}
So the genus is zero exactly for the tame Cantor sets, and a Cantor set is tame if it is tame near each of its points.
\end{example}

\begin{figure}
    \centering
\includegraphics[width=3in]{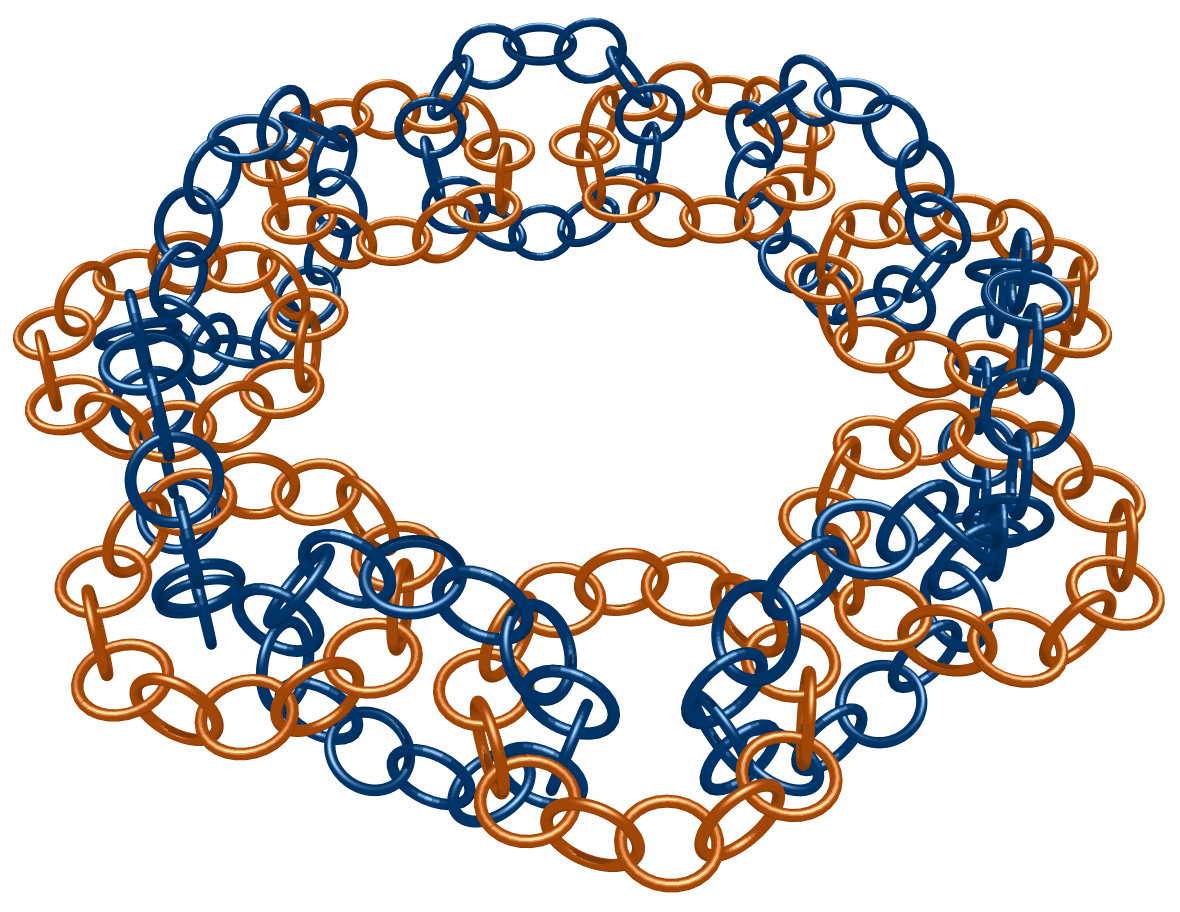}
\caption{The third stage in the construction of Antoine's necklace $\mathcal{A}$. Credit: Allyson Hahn.}
\label{fig:antoine2}
\end{figure}

\begin{example}[Antoine's necklace]
\label{ex:antoine}
Let $\mathcal{A}$ be an Antoine's necklace. Since $\mathcal{A}$ has a defining sequence consisting of solid tori, $g(\mathcal{A})\leq 1$, and since $\mathcal{A}$ is wild, $g(\mathcal{A})\geq 1$ by Example~\ref{ex:tame}. So $g(\mathcal{A})=1$. Moreover $g_x(\mathcal{A})=1$ for every $x\in\mathcal{A}$ \cite{Z1}. The reason is that $\mathcal{A}$ looks the same near each of its points: the part of $\mathcal{A}$ in each torus of the construction is again an Antoine's necklace, see Figure \ref{fig:antoine2}. 
\end{example}

\begin{figure}
\centering
\begin{minipage}{.5\textwidth}
  \centering
  \includegraphics[width=\linewidth]{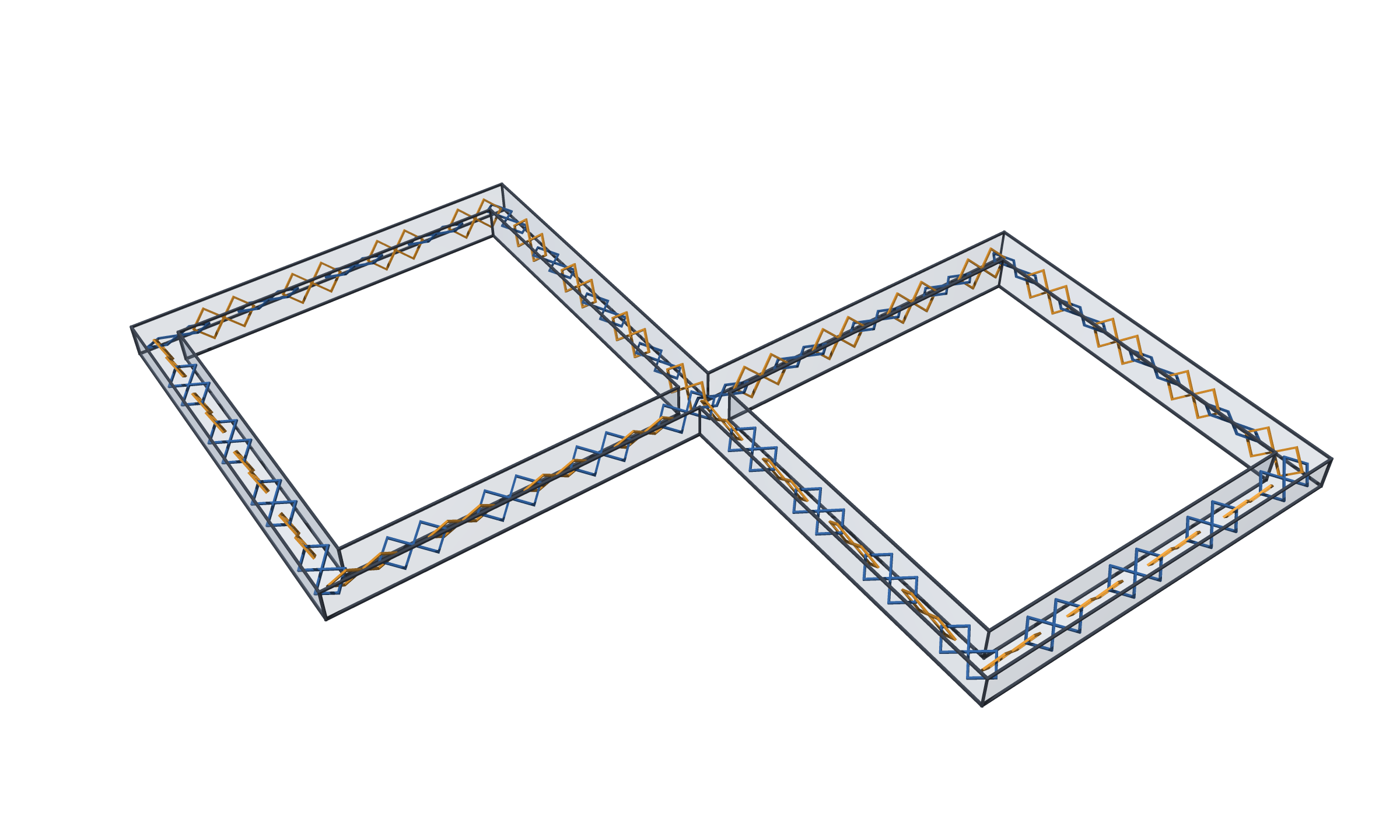}
  \label{fig:genus2A}
\end{minipage}%
\begin{minipage}{.5\textwidth}
  \centering
  \includegraphics[width=\linewidth]{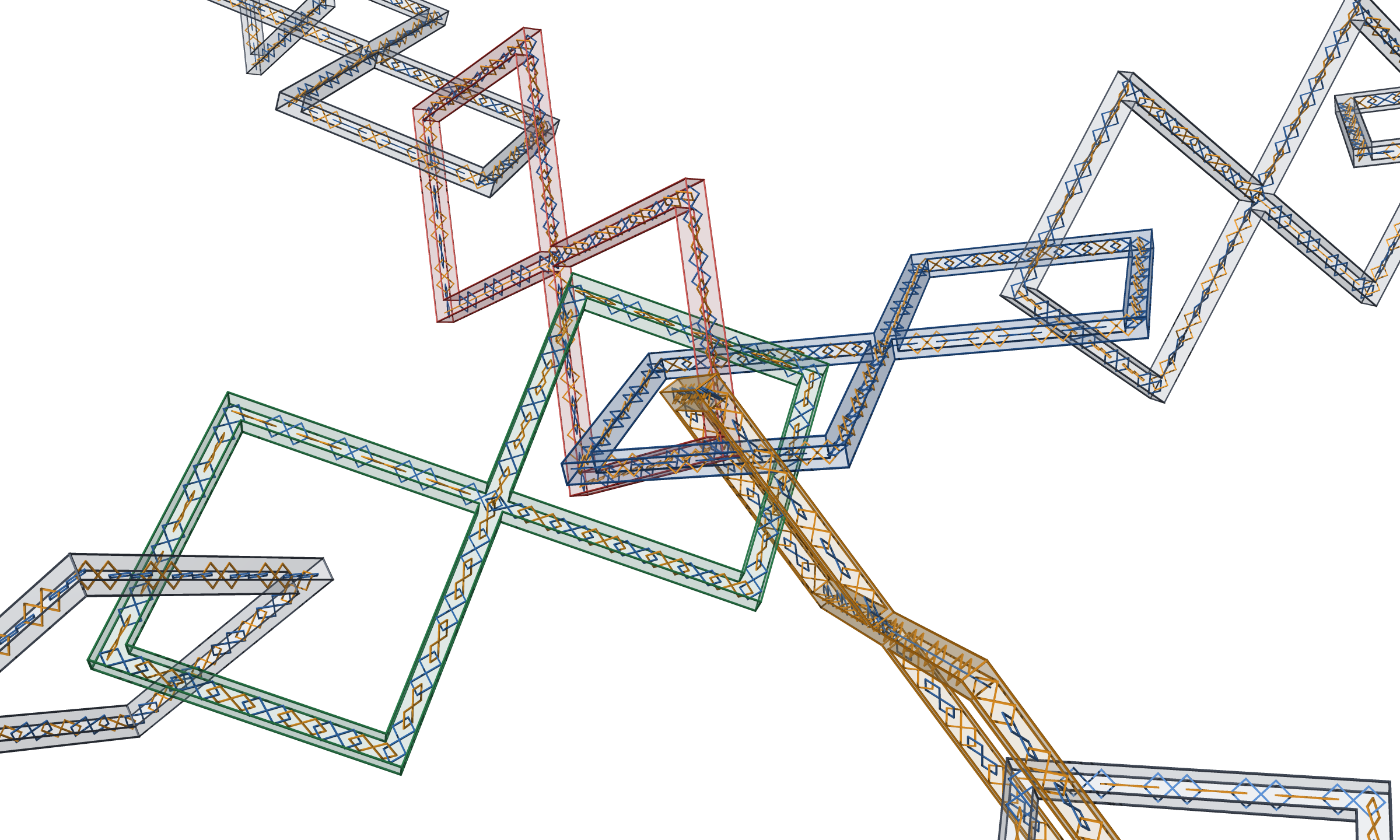}
  \label{fig:genus2E}
\end{minipage}
\caption{The genus $2$ construction illustrating the four-way linking at the cross-over. Credit: Claude (Anthropic).}
\label{fig:genus2}
\end{figure}

\begin{example}[Higher genus]
\label{ex:genus-g}
Examples of genus at least two are harder to come by, because one has to rule out all defining sequences made of solid tori. \v{Z}eljko \cite[Theorem 5]{Z1} showed that for every $g\in\N$ there is a Cantor set $X\subset\R^3$ with $g(X)=g$, and also that there are Cantor sets of infinite genus. In his examples of finite genus there is a single point $z\in X$ with $g_z(X)=g$, while $g_x(X)=1$ for all $x\in X\setminus\{z\}$. The first author and Stoertz \cite[Theorem 1.1]{FleSto22} constructed a self-similar Cantor set $X\subset\R^3$ with $g(X)=2$ and $g_x(X)=2$ for all $x\in X$, see Figure \ref{fig:genus2}, and the authors and Stoertz \cite[Theorem 1.1]{FSV25} did the same for every genus. For each $g\in\N$ there is a self-similar Cantor set $X_g\subset\R^3$ with
\[ g(X_g)=g \qquad\text{and}\qquad g_x(X_g)=g \text{ for all } x\in X_g. \]
The local genus need not be constant. There are Cantor sets of genus $g$, arising as Julia sets, which have points of local genus $g$ and points of local genus $0$; see Theorem \ref{thm:multiplegen} below.
\end{example}

We will see in Section~\ref{s:realize} that the Cantor sets $X_g$ are Julia sets of UQR maps, and in Section~\ref{s:obstr} that \v{Z}eljko's examples of genus $g\geq 2$ and the Cantor sets of infinite genus are not Julia sets of hyperbolic UQR maps.

The genus is a three-dimensional notion. Its definition relies on the classification of handlebodies and on Theorem~\ref{thm:Armentrout}, neither of which has a counterpart in $\R^n$ for $n\geq 4$, and we do not know of an invariant that plays the same role for wild Cantor sets in higher dimensions, see Section~\ref{s:open}.

\subsection{Quasiconformal uniformization and taming}
\label{subsec:qc-taming} 
While every Cantor set in $\S^2$ is tame, a theorem of MacManus \cite{MM2} asserts that every uniformly perfect and uniformly disconnected Cantor set in $\S^2$ is \emph{quasiconformally tame}.

\begin{thm}[{\cite[Theorem 3]{MM2}}]\label{thm:MM}
For a compact set $X\subset \S^2$, there exists a quasiconformal homeomorphism $f:\S^2\to\S^2$ with $f(X)=\mathcal{C}$ if and only if $X$ is uniformly perfect and uniformly disconnected.
\end{thm} 

The theorem says that in the plane the abstract equivalence of Theorem \ref{thm:DS} can always be realized by a map of the ambient space. This is the metric counterpart of the fact that all Cantor sets in the plane are tame. 

MacManus' result clearly fails in $\mathbb{R}^3$ for the same reason that tameness does. Even worse, there exist uniformly perfect and uniformly disconnected Cantor sets $E\subset\R^3$ which are tame, but for which no quasiconformal map of $\R^3$ maps $E$ onto $\cC$ \cite[Proposition 1.4]{FV}. However, as every Cantor set in $\S^n$ is tame in $\S^{n+1}$, every Cantor set in $\S^n$ with nice geometry is quasiconformally tame in $\S^{n+1}$.

\begin{thm}[{\cite[Theorem A]{Vel}}]\label{thm:Vel}
For a compact set $X\subset \S^n$, $n\geq 3$, there exists a quasiconformal homeomorphism $f:\S^{n+1}\to\S^{n+1}$ with $f(X)=\mathcal{C}$ if and only if $X$ is uniformly perfect and uniformly disconnected.
\end{thm} 

We note that both Theorem \ref{thm:MM} and Theorem \ref{thm:Vel} are quantitative in that the quasisymmetric control, the dimension $n$, and the constants of uniform perfectness and uniform disconnectedness are quantitatively related.

\subsection{Wildness and Hausdorff dimension}
\label{subsec:wild-dim}

In the plane, the Hausdorff dimension of a Cantor set, and even of a Cantor Julia set, can be any number in $(0,2)$; see Subsection~\ref{subsec:dimension}. In higher dimensions wildness forces a Cantor set to be large.

\begin{prop}
\label{prop:wild-dim}
Let $n\geq 3$. If $X\subset\R^n$ is a wild Cantor set, then $\dim_H X\geq n-2$.
\end{prop}

This is recorded in \cite[Section 1]{Rushing}, and is a consequence of the theory of the \emph{dimension of embedding}, or \emph{demension}, of \v{S}tan'ko \cite{Sta70,Edw75}. The demension $\operatorname{dem}X$ of a compact set $X\subset\R^n$ is the smallest integer $k$ such that every polyhedron of dimension at most $n-k-1$ can be moved off $X$ by an arbitrarily small isotopy of $\R^n$. It is at least the topological dimension of $X$, and unlike the topological dimension it depends on the embedding. V\"ais\"al\"a \cite{Vai79} showed that
\[ \operatorname{dem}X=\min\{\dim_H h(X): \, h : \R^n\to\R^n \text{ is a homeomorphism}\}, \]
which is the counterpart for embeddings of the classical fact that the topological dimension of a compact metric space is the infimum of the Hausdorff dimensions of its homeomorphic copies. In particular $\dim_HX\geq\operatorname{dem}X$. On the other hand, if $X$ has topological dimension at most $n-3$, then $\operatorname{dem}X$ is either the topological dimension of $X$ or $n-2$, and the first case occurs precisely when small loops in the complement of $X$ bound small disks in the complement of $X$; see \cite[Theorem 1.4]{Edw75} and \cite[Section 1]{Rushing}. For Cantor sets this last property characterizes tameness. Hence a wild Cantor set in $\R^n$ has demension $n-2$, and Proposition~\ref{prop:wild-dim} follows. The same argument shows that the bound is sharp in every dimension: every wild Cantor set in $\R^n$ is equivalently embedded to one of Hausdorff dimension exactly $n-2$.

In $\R^3$, Rushing showed that there are no further restrictions.

\begin{thm}[Rushing {\cite[Theorems 1 and 2]{Rushing}}]
\label{thm:rushing}
For every $s\in[1,3]$ there is a wild Cantor set $X\subset\R^3$ such that $\dim_H(X\cap U)=s$ for every open set $U$ which meets $X$.
\end{thm}

Rushing's Cantor sets are Antoine's necklaces. For $1<s<3$ they are self-similar. Indeed, $X$ is the attractor of $m$ similarities of $\R^3$ with a common ratio $\lambda$, where $m\lambda^s=1$, and the images of a solid torus $T_0$ under these similarities form a closed chain of linked tori in the interior of $T_0$. The Hausdorff dimension of $X$ is then $\log m/\log(1/\lambda)=s$. The point of the proof is that such a chain exists once $\lambda$ is small enough. A chain of $m=\lambda^{-s}$ tori of size comparable to $\lambda$ has length comparable to $m\lambda=\lambda^{1-s}$. If $s>1$ this is as large as we like, and Rushing shows that the chain can be wound many times around the inside of $T_0$ and closed up. If $s<1$ the chain is too short to reach around $T_0$, in accordance with Proposition~\ref{prop:wild-dim}. In the words of \cite{Rushing}, the chains must fall apart precisely at $s=1$. The endpoints $s=1$ and $s=3$ are obtained by letting the number of tori and the ratio depend on the generation, and these two Cantor sets are not self-similar.

\begin{rem}
\label{rem:rushing-higher}
Rushing also states the corresponding result in $\R^n$ for every $n\geq 3$ and every $s\in[n-2,n]$ \cite[Theorem 3]{Rushing}, with Blankinship's construction in place of Antoine's. No details are given, and since it is not known how to carry out Blankinship's construction with similarities, the case $n\geq 4$ is regarded as open, see \cite[Question 4]{GR07} and \cite{Fro}. Only the dimensions $s\in(n-2,n]$ are in question, since Proposition~\ref{prop:wild-dim} and the discussion after it show that there are wild Cantor sets in $\R^n$ of Hausdorff dimension $n-2$ for every $n\geq 3$.
\end{rem}

For Julia sets we obtain the following.

\begin{cor}
\label{cor:wild-julia}
Let $n\geq 3$ and let $f\colon\S^n\to\S^n$ be a UQR map such that $J(f)$ is a wild Cantor set. Then
\[ \dim_HJ(f)\geq n-2. \]
If in addition $f$ is hyperbolic, then $\dim_HJ(f)<n$.
\end{cor}

\begin{proof}
The first statement is Proposition~\ref{prop:wild-dim}, applied after moving $J(f)$ off $\infty$ by a M\"obius map. If $f$ is hyperbolic and $J(f)$ is a Cantor set, then $J(f)$ is uniformly disconnected by \cite[Theorem 1.1]{FV}. As in Subsection~\ref{subsec:geometry}, a uniformly disconnected subset of $\R^n$ is porous, and so has Hausdorff dimension strictly less than $n$.
\end{proof}

Corollary~\ref{cor:wild-julia} should be compared with what is known without the assumption of wildness. The Julia set of a UQR map is uniformly perfect \cite{FleNic11}, which gives $\dim_HJ(f)>0$ with a bound depending on $f$, and no better lower bound holds in general. By a theorem of Nicks and Rose \cite{NicRos26}, for every $n\geq 2$ and every $h\in(0,n)$ there is a hyperbolic UQR map of $\R^n$ of polynomial type whose Julia set is a tame Cantor set of Hausdorff dimension $h$, see Theorem~\ref{thm:NR}.

Thus among Cantor Julia sets in $\S^3$ the tame ones can have any dimension in $(0,3)$, while the wild ones have dimension at least one, and by Example~\ref{ex:tame} these are exactly the ones of positive genus. We do not know whether the bound in Corollary~\ref{cor:wild-julia} is attained, nor which numbers in $[n-2,n]$ are the dimensions of wild Cantor Julia sets. For $n=3$, Rushing's self-similar necklaces are natural candidates. They are uniformly perfect and uniformly disconnected, with one for each dimension $s\in(1,3)$, and the constructions of Section~\ref{s:realize} start from self-similar Cantor sets of this kind.

The relation between genus and Hausdorff dimension is also unclear, even for Cantor sets which are not Julia sets \cite{GR07}. We return to these questions in Section~\ref{s:open}.

We end with a remark on self-similarity in higher dimensions. The known wild Cantor Julia sets in $\S^3$ are all built from self-similar Cantor sets, and it is the similarities that make it possible to define an expanding map near them. It is not known whether Blankinship's construction can be carried out with similarities, which is also the difficulty in Remark~\ref{rem:rushing-higher}. Pankka and Wu \cite{PW2} constructed a wild Cantor set in $\R^4$ which is self-similar in a weaker, quasiconformal sense, and this is enough for it to be a Julia set, see Section~\ref{s:realize}. In dimension $n\geq 5$ no wild Cantor Julia sets are known.

\section{Realizing Cantor Julia sets}
\label{s:realize}

In this section we describe how UQR maps with prescribed Cantor Julia sets are constructed. All of the known constructions rest on one principle, which goes back to the conformal trap of Iwaniec and Martin in Example~\ref{ex:trap}. The map is conformal near the Cantor set, it is already known to be UQR near an attracting fixed point, and every orbit crosses the region in between, where the map has distortion, a bounded number of times. We first isolate this principle, and then go through the examples in increasing order of topological complexity from tame Cantor sets, to wild Cantor sets in $\S^3$, and finally to what is known in higher dimensions. All of the maps constructed in this section are hyperbolic, with the possible exception of those of Theorem~\ref{thm:PW}.

\subsection{The principle}
\label{subsec:principle}

\begin{lem}
\label{lem:trap}
Let $f\colon\S^n\to\S^n$ be a non-constant quasiregular map. Suppose that there are open sets $W,V\subset\S^n$ and constants $N\in\N$ and $K'\geq 1$ such that
\begin{enumerate}[(i)]
\item $f$ is conformal on $W$,
\item $f(V)\subset V$, and every iterate of $f|_V$ is $K'$-quasiregular,
\item for almost every $x\in\S^n$, at most $N$ of the points $f^j(x)$, $j\geq 0$, lie outside $W\cup V$.
\end{enumerate}
Then $f$ is UQR, and $K(f^m)\leq K(f)^NK'$ for every $m\in\N$.
\end{lem}

Indeed, by the chain rule the distortion of $f^m$ at $x$ is controlled by the distortion of $f$ at the points $x,f(x),\dots,f^{m-1}(x)$. The points of this orbit which lie in $W$ contribute nothing to the distortion, at most $N$ of them lie outside $W\cup V$ and each of these contributes a factor of at most $K(f)$ by \eqref{eq:Kcomp}, and once the orbit enters $V$ it stays there, so that the rest of the composition is an iterate of $f|_V$.

In the applications below, $V$ is a neighbourhood of an attracting or superattracting fixed point, on which $f$ is either conformal, so that $K'=1$, or equal to a map which is already known to be UQR, such as a power map from Example~\ref{ex:power}. The set $W$ is a neighbourhood of the Cantor set $X$ that we wish to realize, and $X$ is the attractor of an iterated function system. Suppose that $\varphi_1,\dots,\varphi_m$ are contracting similarities, or more generally M\"obius maps, and that $D$ is a compact set such that $\varphi_1(D),\dots,\varphi_m(D)$ are pairwise disjoint subsets of the interior of $D$. If
\[ f=\varphi_i^{-1} \quad\text{on } \varphi_i(D), \qquad i=1,\dots,m, \]
then the set of points whose orbits never leave $\varphi_1(D)\cup\dots\cup\varphi_m(D)$ is precisely the attractor set $X$ of $\{\varphi_1,\dots,\varphi_m\}$, which is a Cantor set. Let
\[ Y=\S^n\setminus\bigcup_{i=1}^m\varphi_i(\operatorname{int}D), \]
and suppose in addition that $f(Y)\subset Y$ and that every orbit in $Y$ converges to the fixed point in $V$. Then the complement of $X$ is the basin of that fixed point, and $J(f)=X$. Moreover, $f$ is injective on each $\varphi_i(D)$, so the branch set of $f$ is contained in the closed, forward invariant set $Y$, and hence so is the post-branch set. Since $X$ does not meet $Y$, the map $f$ is hyperbolic.

So the dynamics takes care of itself. The whole difficulty is to define $f$ on the intermediate region $D\setminus\bigcup_i\varphi_i(D)$, and between $D$ and $V$, as a quasiregular map which matches the values already prescribed on the boundary. This is an extension problem for branched covers, and it is here that the way in which $X$ sits in space matters.

\subsection{Tame Cantor Julia sets}
\label{subsec:tame-julia}

Recall from Theorem~\ref{thm:ternary} that the standard Cantor set $\cC$ is not the Julia set of any rational map of $\S^2$. The conformal trap of Iwaniec and Martin \cite{IM96} shows that it is nevertheless the Julia set of a UQR map of $\S^n$, in every dimension.

\begin{thm}[{\cite{IM96}}, {\cite[Lemma 4.2]{FV}}] 
\label{thm:cantor}
For each $n\geq 2$, there exists a hyperbolic UQR map of $\S^n$ whose Julia set is the standard Cantor set $\cC$.
\end{thm}

\begin{proof}
Let 
\[ p_0=(-1,0,0,\dots,0), \quad p_1=(0,1,0,\dots,0), \quad p_2 = (0,-1,0,\dots,0)\]
and let $g:\S^n \to \S^n$ so that if $(r,\theta,x_3,\dots,x_n) \in \R^n$ in polar coordinates,  
\[ g(r,\theta,x_3,\dots,x_n) = (r,2\theta,x_3,\dots,x_n).\]
It is easy to see that $g$ is a quasiregular map with branch set the closure of the codimension-two subspace $\{(0,0)\}\times\R^{n-2}$, and that
\[ g^{-1}(p_0) = \{p_1,p_2\}, \quad g(p_0) = (1,0,\dots,0).\]

Note that $g^{-1}(B(p_0,\frac12))$ has exactly two components, one containing $p_1$ and another containing $p_2$. Choose positive constants $a,b$ so that $b<a/2$ and
\begin{enumerate}
\item $B(p_i,a) \subset g^{-1}(B(p_0,\frac12))$ for $i=1,2$;
\item $B(p_0,b) \subset g(B(p_i,a))$ for $i=1,2$;
\item $g(B(p_0,b)) \subset B(g(p_0),a) \subset g(B(p_0,\frac12))$.
\end{enumerate} 
See Figure \ref{fig:contrap}.

\begin{figure}[h]
\centering
\includegraphics[width=0.6\linewidth]{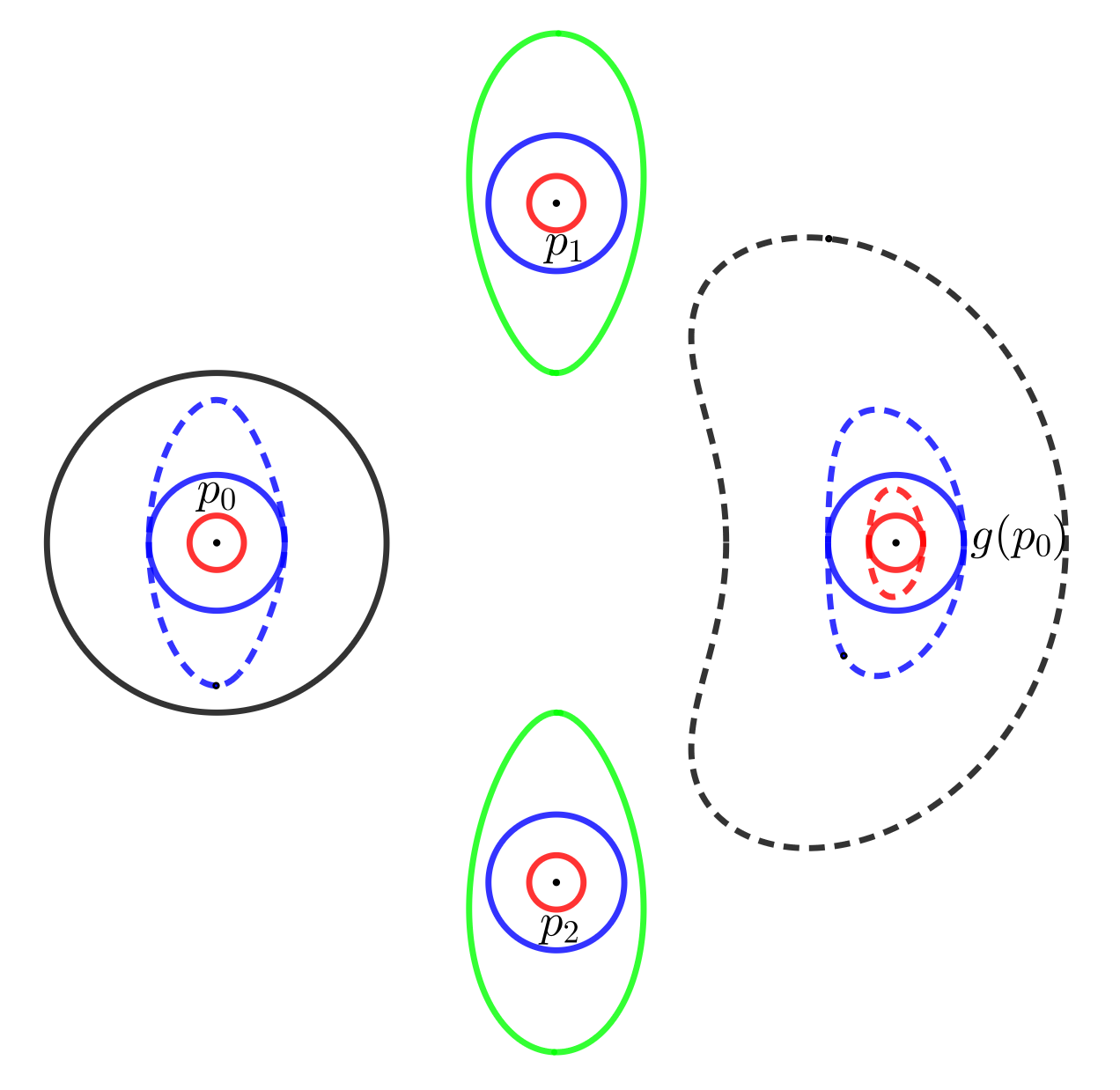}
\caption{Every black ball has radius $\frac12$, every blue ball has radius $a$, and every red ball has radius $b$. Shapes with dotted lines represent images under $g$. The green region represents the two components of $g^{-1}(B(p_0,\frac12))$.}
\label{fig:contrap}
\end{figure}

Now we define $\tilde{g}: \R^n \to \R^n $ with the following rules
\begin{enumerate}
\item $\tilde{g}|{\S^n \setminus \bigcup_{i=0,1,2}B(p_i,a)} = g|{\R^n \setminus \bigcup_{i=0,1,2}B(p_i,a)}$;
\item for each $i=0,1,2$, $\tilde{g}|{B(p_i,b)}$ is a translation of $B(p_i,b)$ onto $B(g(p_i),b)$;
\item on each annulus $B(p_i,a)\setminus B(p_i,b)$, $\tilde{g}$ is defined as the quasiconformal extension of $\tilde{g} : \partial B(p_i,a)\cup \partial B(p_i,b) \to g(\partial B(p_i,a)) \cup\partial B(g(p_i),b)$ given by Sullivan's Annulus Theorem \cite[Theorem 3.17]{TukiaVais-LIPandLQCextension}.
\end{enumerate}

Finally, define $G: \S^n  \to \S^n $ by $G = \Phi\circ \tilde{g}$ where $\Phi: \S^n \to \S^n$ is the conformal inversion that maps $\partial B(p_0,b)$ onto itself.

By construction, $G|{B(p_0,b)}$ is conformal and if an orbit ever ends up in $B(p_0,b)$, it stays there. This is called a conformal trap. It turns out that the only way an orbit does not end up in $B(p_0,b)$ is if it stays in $B(p_1,b) \cup B(p_2,b)$. However, $G$ is also conformal on this set. 
So Lemma~\ref{lem:trap} applies with $W=B(p_1,b)\cup B(p_2,b)$, $V=B(p_0,b)$, $N=1$ and $K'=1$.

It follows that $G$ is UQR, the Julia set of $G$ is a tame Cantor set contained in $B(p_1,b)\cup B(p_2,b)$ (see \cite{MP}) and that $\mathcal{B}(G) = \mathcal{B}(g) = (\{(0,0)\}\times\R^{n-2}) \cup \{ \infty \}$. Moreover, if $x \in \mathcal{B}(G)$, then $\tilde{g}(x)= x$ and $G(x) \in B(p_0,b)$. On the other hand, for any $x\in B(p_0,b)$, we have $G(x) \in B(p_0,b)$. Therefore, $$\mathcal{P}(G) \subset B(p_0,b) \cup (\{(0,0)\}\times\R^{n-2}) \cup \{ \infty \}$$ and $G$ is hyperbolic.

To finish the proof, it remains to find a quasiconformal map $h\colon\S^n\to\S^n$ with $h(J(G))=\cC$. The two inverse branches of $G$ on $\S^n\setminus B(p_0,b)$ are M\"obius maps which preserve the plane $P=\R^2\times\{0\}$, because $p_0,p_1,p_2\in P$. Hence $J(G)$, which is the attractor of these two maps, is contained in $P$. It is uniformly perfect and uniformly disconnected, so by Theorem~\ref{thm:MM} there is a quasiconformal map of $P$ which maps $J(G)$ onto $\cC$, and this extends to a quasiconformal map $h$ of $\S^n$ by \cite{TukVais}. The map $f=h\circ G\circ h^{-1}$ is the desired UQR map.
\end{proof}

Neither the map $G$ constructed in the proof nor any conjugate of it is of polynomial type. A point $q$ with $G^{-1}(q)=\{q\}$ would be a fixed point of $G$ in the branch set, whereas $G$ maps its branch set into the trap, which does not meet the branch set. Maps of polynomial type with tame Cantor Julia sets require a different starting point, and in dimension $n\geq 3$ they were constructed only recently.

\begin{thm}[Nicks {\cite[Theorem 1]{Nic26}}]
\label{thm:nicks}
For each $n\geq 3$, there exists a hyperbolic UQR map $f\colon\R^n\to\R^n$ of polynomial type whose Julia set is a tame Cantor set.
\end{thm}

The construction starts from the power map $f_2$ of Example~\ref{ex:power}, which has degree $2^{n-1}$, with the Zorich map chosen so that $f_2$ is injective on each of the $2^{n-1}$ regions $Q_s$ into which the coordinate hyperplanes $\{x_j=0\}$, $j=1,\dots,n-1$, divide a large ball $B(0,R)$. Each $Q_s$ contains a ball $B_s$ centred in the hyperplane $\{x_n=0\}$, and $f$ is defined to be the similarity of $B_s$ onto $B(0,R)$. Outside $B(0,R)$ the map $f$ is equal to $f_2$, and near the boundary of each $Q_s$ it is a small modification of $f_2$ which maps into $\{|x|>R\}$. Since $f_2$ is injective on $Q_s$, no branching is needed to connect these, and $f$ is defined on the rest of $Q_s$ by the quasiconformal annulus theorem \cite[Theorem 3.17]{TukiaVais-LIPandLQCextension}. Lemma~\ref{lem:trap} applies with $W=\bigcup_sB_s$, $V=\{|x|>R\}$ and $N=1$. The Julia set is the attractor of the $2^{n-1}$ similarities $x\mapsto x/(3\sqrt n)+a_s$, where $a_s$ is the centre of $B_s$, and it lies in the hyperplane $\{x_n=0\}$.

In dimension two this is the end of the story for hyperbolic maps. Combining Theorem~\ref{thm:MM} with Theorem~\ref{thm:cantor}, the authors obtained in \cite{FV} the following classification.

\begin{thm}[{\cite[Theorems 1.1 and 1.2]{FV}}] 
\label{thm:UQR2dim}
A Cantor set $X\subset\S^2$ is the Julia set of a hyperbolic UQR map of $\S^2$ if and only if $X$ is uniformly perfect and uniformly disconnected.
\end{thm}

Therefore, the Cantor sets in $\R$ which are Julia sets of UQR maps of $\S^2$ but not of rational maps include the whole family $\cC_\lambda$, $0<\lambda<1$, and their Hausdorff dimensions $\log 2/\log(2/(1-\lambda))$ fill out the interval $(0,1)$.

By Theorem~\ref{thm:sullivan-tukia} every UQR map of $\S^2$ is a quasiconformal conjugate of a rational map which is the content of \eqref{eq:qc-closure}. Theorem~\ref{thm:ternary} and Theorem~\ref{thm:UQR2dim} together show that the family of Julia sets of rational maps is strictly smaller than the family of Julia sets of UQR maps of $\S^2$, and so is not invariant under quasiconformal maps. It follows that no property that distinguishes $\cC$ from the Julia sets of rational maps can be quasiconformally invariant. This rules out uniform perfectness, uniform disconnectedness and every other notion from Subsection~\ref{subsec:geometry}, and explains why the proof of Theorem \ref{thm:gap-ratios} had to work with the derivative.

We return to the forward direction of Theorem~\ref{thm:UQR2dim} in Section~\ref{s:obstr}. Together with Theorem~\ref{thm:sullivan-tukia}, it says that the Cantor Julia sets of hyperbolic UQR maps of $\S^2$ are exactly the quasiconformal images of the Julia set of $z^2+c$, for any one $c\notin\mathcal{M}$.

Theorem~\ref{thm:UQR2dim} applies in particular to attractors of iterated function systems. Following \cite[Definition 1.2]{Fle19}, we say that an iterated function system $\{\varphi_1,\dots,\varphi_m\}$ of contracting similarities of $\R^n$ satisfies the \emph{strong ball open set condition} if there is a topological ball $B\subset\R^n$, that is, the image of the closed unit ball under a homeomorphism of $\R^n$, such that $\varphi_1(B),\dots,\varphi_m(B)$ are pairwise disjoint and contained in the interior of $B$. The attractor is then a uniformly perfect and uniformly disconnected Cantor set. 

For $n=2$ it was shown in \cite[Theorem 1.3]{Fle19} that such an attractor is the Julia set of a UQR map of $\S^2$, which is now a special case of Theorem~\ref{thm:UQR2dim}. Without any separation condition, the attractor of a conformal iterated function system in dimension two or three is still the Julia set of a quasiregular semigroup \cite{Fle19}, but in general not of a single map. For example, it may have interior.

As observed in \cite{Nic26}, these maps can be used in place of the map $G$ above in the realization theorems below, Theorems~\ref{thm:sbosc} and~\ref{thm:realization}, which then produce maps of polynomial type. In particular, $\cC\subset\R^n$ is the Julia set of a hyperbolic UQR map of polynomial type for every $n\geq 2$.

\begin{thm}[Nicks--Rose {\cite{NicRos26}}]
\label{thm:NR}
Let $n\geq 2$, and write $\dim_P$ for packing dimension.
\begin{enumerate}[(i)]
\item For all $0<h\leq p<n$ there is a hyperbolic UQR map $f\colon\R^n\to\R^n$ of polynomial type such that $J(f)$ is a tame Cantor set with $\dim_H J(f)=h$ and $\dim_P J(f)=p$.
\item For every $\varepsilon>0$ there are a hyperbolic UQR map $f\colon\R^n\to\R^n$ of polynomial type with a Cantor Julia set and an open set $U$ meeting $J(f)$ such that $\dim_H(U\cap J(f))<\varepsilon$ and $\dim_H J(f)>n-\varepsilon$.
\item If $f\colon\S^n\to\S^n$ is a UQR map all of whose iterates are $K$-quasiregular, then $\dim_H J(f)\leq K^{1/(n-1)}\dim_H(U\cap J(f))$ for every open set $U$ meeting $J(f)$.
\end{enumerate}
\end{thm}

For a hyperbolic UQR map with a Cantor Julia set we have $0<\dim_H J(f)\leq\dim_P J(f)<n$, by uniform perfectness and porosity, so (i) is sharp. For a hyperbolic rational map the Julia set is Ahlfors regular, its Hausdorff and packing dimensions agree, and every relatively open subset has the same dimension, see Subsection~\ref{subsec:dimension}. Parts (i) and (ii) show that all of this fails for hyperbolic UQR maps, already in dimension two. The Cantor sets in (i) are products of Cantor sets in $\R$ in which the contraction ratio alternates between two values on longer and longer blocks of generations, and the point is that such a set is the image of $\cC$ under a quasiconformal map of $\R^n$. Part (iii) does not require hyperbolicity.

\subsection{Cantor Julia sets in \texorpdfstring{$\S^3$}{S3}}
\label{subsec:s3}

The situation for $n=3$ is dramatically more complicated due to the existence of wild and \emph{quasiconformally wild} Cantor sets. We consider tame and wild Cantor sets separately.

For tame Cantor sets, the result for attractors extends from dimension two.

\begin{thm}[{\cite[Theorem 1.3]{FV}}] 
\label{thm:sbosc}
If $X\subset\R^3$ is the attractor of an iterated function system of similarities satisfying the strong ball open set condition, then there is a quasiconformal map of $\R^3$ which maps $\cC$ onto $X$. Consequently $X$ is the Julia set of a hyperbolic UQR map of $\S^3$.
\end{thm}

The second statement follows from the first by conjugating the map of Theorem~\ref{thm:cantor}, and by \cite{Nic26} the map can be taken to be of polynomial type. The key obstacle to extending Theorem~\ref{thm:sbosc} to higher dimensions is the lack of results that approximate orientation-preserving homeomorphisms by orientation-preserving diffeomorphisms. We do not know which tame Cantor sets in $\S^3$ are Julia sets of hyperbolic UQR maps, see Section~\ref{s:open}.

Wild Cantor sets present more subtleties and, as we will see in Section~\ref{s:obstr}, not all of them can arise as Julia sets of hyperbolic UQR maps, even when their geometry is as good as possible. The first named author and Wu \cite{FlWu} were the first to show that wild Cantor sets can arise as Julia sets of UQR maps.

\begin{thm}[{\cite[Theorem 1.1]{FlWu}}] 
\label{thm:FW}
Let $m$ be the square of a sufficiently large even integer. Then there are a self-similar Antoine's necklace $\mathcal{A}\subset\R^3$, constructed with $m$ tori at each stage, and a hyperbolic UQR map $f\colon\R^3\to\R^3$ of polynomial type and degree $m$ such that $J(f)=\mathcal{A}$. In particular, $g_x(J(f))=1$ for all $x\in J(f)$.
\end{thm}

We sketch the construction, since the later examples follow the same pattern. Let $T_0$ be a solid torus and let $\varphi_1,\dots,\varphi_m$ be similarities such that the tori $T_i=\varphi_i(T_0)$ form a chain in the interior of $T_0$, as in Subsection~\ref{subsec:tame}. Let $M_1=T_1\cup\dots\cup T_m$, and write $m=d^2$. Choose a ball $B_0=B(0,r)$ with $r>1$ which contains $T_0$, and let $B_{-1}=B(0,r^d)$, which is the image of $B_0$ under the power map $f_d$. The map $f$ is defined in four pieces, each of which is mapped onto the next:
\begin{equation}
\label{eq:FW-pieces}
\begin{array}{lll}
\text{on} & f \text{ is} & \text{with image}\\[2pt]
\hline\\[-8pt]
T_i,\ i=1,\dots,m & \text{the similarity } \varphi_i^{-1} & T_0\\[2pt]
T_0\setminus\operatorname{int}M_1 & \text{a branched cover } F \text{ of degree } m & B_0\setminus\operatorname{int}T_0\\[2pt]
B_0\setminus\operatorname{int}T_0 & \text{a branched cover of degree } m & B_{-1}\setminus\operatorname{int}B_0\\[2pt]
\R^3\setminus\operatorname{int}B_0 & \text{the power map } f_d \text{ of degree } d^2 & \R^3\setminus\operatorname{int}B_{-1}
\end{array}
\end{equation}
The first and last rows are forced by Subsection~\ref{subsec:principle}, and they prescribe the boundary values of the two branched covers in the middle. These are constructed as BLD maps.

The map $F$ in the second row is where the necklace is unlinked. The winding map of degree $m/2$ about the axis of $T_0$ maps $T_0$ onto itself as an unbranched cover, and maps the chain of $m$ tori onto a chain of two linked tori. A rotation through the angle $\pi$ about a suitable line interchanges these two tori. The quotient of $T_0$ by this rotation is a ball, the quotient map is a branched cover of degree two which is branched along the axis of the rotation, and the image of the two linked tori is a single unknotted solid torus. Composing the two maps, and identifying the result with $B_0\setminus\operatorname{int}T_0$, gives $F$, and with some care $F$ agrees with $\varphi_i^{-1}$ on $\partial T_i$. This is the reason why $m$ is even, and the degree of the power map is the reason why $m$ is a square.

The map in the third row has to extend $F$ on $\partial T_0$ and $f_d$ on $\partial B_0$. Its existence follows from a theorem of Berstein and Edmonds \cite[Theorem 6.2]{BE79} that states if $W$ is a compact, connected, oriented piecewise linear $3$-manifold with two boundary components, then any pair of orientation-preserving piecewise linear branched covers of the same degree, at least three, from the two components of $\partial W$ onto the two boundary spheres of $\S^3$ with two disjoint open balls removed can be extended to a branched cover of $W$ onto that set. See \cite[Theorem 3.1]{PRW} for a version with more boundary components. The theorem is special to dimension three, and this is one of the two reasons why the construction is restricted to that dimension. We return to this in Subsection~\ref{subsec:higher}.

Lemma~\ref{lem:trap} now applies with $W=\operatorname{int}M_1$, $V=\R^3\setminus B_0$ and $N=2$, so $f$ is UQR. Here $Y=\S^3\setminus\operatorname{int}M_1$ is mapped by $f$ into $\S^3\setminus\operatorname{int}T_0\subset Y$, and every orbit in $Y$ escapes to $\infty$. So, as in Subsection~\ref{subsec:principle}, the Julia set of $f$ is the attractor $\mathcal{A}$ of $\{\varphi_1,\dots,\varphi_m\}$, and $f$ is hyperbolic.

Later, the first named author and Stoertz \cite{FleSto22} constructed a hyperbolic UQR map whose Julia set has genus $2$. Although \v{Z}eljko \cite{Z1} had already constructed wild Cantor sets of every genus, as we will see in Section~\ref{s:obstr} these examples cannot be realized as Julia sets of hyperbolic UQR maps, and so a new Cantor set was needed.

\begin{thm}[{\cite{FleSto22}}] 
\label{thm:g=2}
There exists a hyperbolic UQR map $f$ of $\S^3$ whose Julia set is a wild Cantor set with $g_x(J(f))=2$ for all $x\in J(f)$.
\end{thm}

More generally, the two authors with Stoertz \cite{FSV25} showed that wild Cantor sets of any genus can arise as Julia sets of hyperbolic UQR maps.

\begin{thm}[{\cite[Theorem 1.1]{FSV25}}] 
\label{thm:g}
For each $g\in\N$, there exists a hyperbolic UQR map $f_g$ of $\S^3$ of polynomial type whose Julia set is the self-similar Cantor set $X_g$ of Example~\ref{ex:genus-g}. In particular, $g_x(J(f_g))=g$ for all $x\in J(f_g)$.
\end{thm}

The Cantor set of Theorem~\ref{thm:g} in the special case $g=1$ is an Antoine's necklace, but in the case $g=2$ it is different from that of Theorem~\ref{thm:g=2}. In both theorems the map is defined by the scheme \eqref{eq:FW-pieces}, with a handlebody of genus $g$ in place of $T_0$. The topological work lies in arranging the copies of the handlebody so that the genus can be computed, and at the same time so that there is a branched cover $F$ which unlinks them. The latter is again a composition of winding maps and quotients by rotations, and its degree dictates the degree of the map near $\infty$, for which the power maps $f_d$ are replaced by other UQR maps with Julia set $\S^2$ \cite[Section 5]{FSV25}.

All of the examples above have constant local genus, so it is natural to ask if this is always the case for Julia sets which are Cantor sets. It is not.

\begin{thm}[{\cite[Theorem 1.5]{FSV25}}] 
\label{thm:multiplegen}
For each $g\in\N$ there exists a hyperbolic UQR map $f$ of $\S^3$ such that $J(f)$ is a Cantor set of genus $g$ which has points of local genus $g$ and points of local genus $0$.
\end{thm}

The idea is to add similarities to the iterated function system which generates $X_g$. The branched cover $F$ is injective on small balls away from its branch set, and the new copies of the handlebody are placed inside such balls and their preimages. The enlarged attractor $Y_g$ contains $X_g$, and it also contains points which have a neighbourhood basis of balls in a defining sequence, and so have local genus $0$. Since $F$ can be modified to be a similarity on the new pieces, the scheme \eqref{eq:FW-pieces} still applies. It would be interesting to know which sets of non-negative integers can arise as the set of local genera of a Cantor Julia set, see Section~\ref{s:open}.

These constructions do not say which self-similar wild Cantor sets in $\S^3$ are Julia sets. Each of them depends on a branched cover $F$ which is built by hand, using the symmetries of a particular arrangement of handlebodies. For instance, we do not know whether the self-similar Antoine's necklaces of Rushing, discussed after Theorem~\ref{thm:rushing}, are Julia sets, although they are uniformly perfect and uniformly disconnected. Their chains wind many times around $T_0$ and do not have the rotational symmetry used above.

\subsection{Higher dimensions}
\label{subsec:higher}

If a Cantor set $E\subset\S^n$, $n\geq 4$, is the image of $\cC$ under a quasiconformal map of $\S^n$, then by Theorem~\ref{thm:cantor} it is the Julia set of a hyperbolic UQR map. Beyond this, very few Cantor Julia sets are known. The two ingredients of Subsection~\ref{subsec:s3} which are known only in dimension three are the existence of self-similar wild Cantor sets and the extension theorem of Berstein and Edmonds. Pankka and Wu \cite{PW2} found substitutes for both in dimension four. The first is an Antoine--Blankinship necklace in $\R^4$ which is not self-similar, but for which the pieces of the construction fall into two similarity classes. The second is a method for constructing quasiregular branched covers of manifolds with boundary, with distortion independent of the degree, as extensions of Alexander maps.

\begin{thm}[{\cite[Theorem 1.1.4]{PW2}}] 
\label{thm:PW}
For each $k\in\N$ there exists a UQR map $f\colon\S^4\to\S^4$ of degree at least $k$ such that $J(f)$ is a wild Cantor set.
\end{thm}

The restriction to $n=4$ comes from the Cantor set and not from the extension method, which works in every dimension $n\geq 3$. For $n\geq 5$ it is not known whether there is a wild Cantor set in $\S^n$ which is the Julia set of a UQR map.

On the other hand, if we are allowed to increase the dimension by one, then the geometric conditions of Theorem~\ref{thm:UQR2dim} suffice. Recall from Theorem~\ref{thm:Vel} that every uniformly perfect and uniformly disconnected Cantor set in $\R^n$ is the image of $\cC$ under a quasisymmetric map of $\R^{n+1}$. Conjugating the map of Theorem~\ref{thm:cantor} by this map gives the following.

\begin{thm}[{\cite[Theorem 1.2]{FV}}] 
\label{thm:realization}
Let $n\geq 3$, and identify $\R^n$ with $\R^n\times\{0\}\subset\R^{n+1}$. If $E\subset\R^n$ is a uniformly perfect and uniformly disconnected Cantor set, then there exists a hyperbolic UQR map $f$ of $\S^{n+1}$ such that $J(f)=E$.
\end{thm}

By \cite{Nic26} the map can be taken to be of polynomial type. For $n=3$ the increase in dimension cannot be avoided, as we will see in Section~\ref{s:obstr}. In Theorem~\ref{thm:realization} the set $E$ may be wild in $\R^n$, but it is tame in $\R^{n+1}$, as in Subsection~\ref{subsec:tame}. So the theorem produces no wild Julia sets, and the wild examples of this section, in dimensions three and four, remain the only ones.

\section{Obstructions, metric and topological}
\label{s:obstr}

We now turn to necessary conditions for a Cantor set to be a Julia set. The only condition we know that must hold for the Julia set of every UQR map is uniform perfectness, Proposition~\ref{prop:julia-basic}(v). Theorem~\ref{thm:NR}(iii) also holds for every UQR map, but it is a lower bound for the distortion of a map with a given Julia set, in terms of the dimensions of the set and of its relatively open subsets. The other obstructions in this section are for hyperbolic maps.

\subsection{Metric obstructions}
\label{subsec:metric-obstr}

\begin{example}\label{ex:0}
Let $n\in\N$. We identify subsets of $\R$ with subsets of $\R\times\{0\}^{n-1}$ inside $\S^n$. Let $1/2>a_1 \geq a_2 \geq \cdots >0$ be a decreasing sequence with $\lim_{m\to\infty}a_m =0$. Let $I = [0,1]$ and let $I_1,I_2$ be the two disjoint closed subintervals of $I$ with lengths $|I_1|=|I_2| = a_1|I|$ which contain the endpoints of $I$. Assuming that we have defined $I_{i_1\cdots i_m} $ for some $m\in\N$ and $i_1,\dots,i_m \in \{1,2\}$, let $I_{i_1\cdots i_m1},I_{i_1\cdots i_m2}$ be the two disjoint closed subintervals of $I_{i_1\cdots i_m}$ with lengths $|I_{i_1\cdots i_m1}|=|I_{i_1\cdots i_m2}| = a_{m+1}|I_{i_1\cdots i_m}|$. Define the Cantor set
\[ E = \bigcap_{m\in\N}\bigcup_{i_1,\dots,i_m \in \{1,2\}}I_{i_1\cdots i_m}.\]
It is easy to check that $E$ is not uniformly perfect so it is not a Julia set of any UQR map of $\S^n$.
\end{example}

For the rest of this section we focus on hyperbolic UQR maps. The following is the higher-dimensional version of Theorem~\ref{thm:hyp-ud}.

\begin{thm}[{\cite[Theorem 1.1]{FV}}]\label{thm:obstr1}
Let $n\geq 2$. If $f\colon\S^n\to\S^n$ is a hyperbolic UQR map and the Julia set is totally disconnected, then it is uniformly disconnected.
\end{thm}

The proof follows the conformal elevator argument sketched after Theorem~\ref{thm:hyp-ud}, with two changes. First, there is no expanding metric to appeal to. Instead, hyperbolicity is used to find a neighbourhood $U$ of $J(f)$ which does not meet the post-branch set and an iterate $f^N$ such that the closure of $f^{-N}(U)$ is contained in $U$ \cite[Lemma 3.4]{FV}. Together with Proposition~\ref{prop:hyperbolic}(i), this implies that every sufficiently small ball $B(x,r)$ centred at a point of $J(f)$ is mapped injectively by some iterate $f^m$ onto a set which contains a ball of a fixed radius $r_0$. Second, Koebe's theorem is replaced by the fact that $f^m$ is $K$-quasiconformal on $B(x,r)$ with $K$ independent of $m$, since $f$ is UQR, and that a $K$-quasiconformal map of a ball is quasisymmetric on a smaller concentric ball (the so-called egg-yolk principle), with control depending only on $n$ and $K$ \cite[Theorem 11.14]{Heinonen}. So $J(f)$ is \emph{quasi-self-similar}: every small piece of $J(f)$ is a copy of a piece of fixed size, up to a quasisymmetric map with uniform control \cite[Theorem 3.5]{FV}. A compact, totally disconnected set splits at the fixed scale $r_0$ into finitely many pieces which are a definite distance apart, and pulling these back by the iterates of $f$ gives the sets required in Definition~\ref{def:ud} at every scale \cite[Lemma 3.1]{FV}.

Combining Theorem~\ref{thm:obstr1} with Proposition~\ref{prop:julia-basic}(v) and Theorem~\ref{thm:DS}, we see that if $f$ is a hyperbolic UQR map of $\S^n$ and $J(f)$ is a Cantor set, then $J(f)$ is a quasisymmetric image of $\cC$. So as metric spaces, up to quasisymmetry, the Cantor Julia sets of hyperbolic UQR maps are all the same, in every dimension. In particular they are porous and have Hausdorff dimension less than $n$, see Corollary~\ref{cor:wild-julia}. For $n=2$ the two conditions are also sufficient, by Theorem~\ref{thm:UQR2dim}, and the remaining subsections explain why this is not so for $n=3$.

\begin{example}\label{ex:nonUD}
We use the same notation and convention as in Example \ref{ex:0}. Let $0<a_1 \leq a_2 \leq \cdots <1/2$ be an increasing sequence with $\lim_{m\to\infty}a_m =1/2$. Let $I = [0,1]$ and let $I_1,I_2$ be the two disjoint closed subintervals of $I$ with lengths $|I_1|=|I_2| = a_1|I|$ which contain the endpoints of $I$. Assuming that we have defined $I_{i_1\cdots i_m} $ for some $m\in\N$ and $i_1,\dots,i_m \in \{1,2\}$, let $I_{i_1\cdots i_m1},I_{i_1\cdots i_m2}$ be the two disjoint closed subintervals of $I_{i_1\cdots i_m}$ with lengths $|I_{i_1\cdots i_m1}|=|I_{i_1\cdots i_m2}| = a_{m+1}|I_{i_1\cdots i_m}|$ which contain the endpoints of $I_{i_1\cdots i_m}$. Define the Cantor set
\[ E = \bigcap_{m\in\N}\bigcup_{i_1,\dots,i_m \in \{1,2\}}I_{i_1\cdots i_m} .\]
It is easy to check that $E$ is uniformly perfect but not uniformly disconnected so, by Theorem \ref{thm:obstr1}, it is not a Julia set of any hyperbolic UQR map of $\S^n$.
\end{example}

Hyperbolicity cannot be dropped from Theorem~\ref{thm:obstr1} when $n=2$: the Cantor Julia sets of Theorem~\ref{thm:yang} have Hausdorff dimension two, and so are not uniformly disconnected. For $n\geq 3$ no UQR map with a Cantor Julia set is known which is not hyperbolic, see Problem~\ref{prob:nonhyp}.

\subsection{Topological obstructions in dimension three}
\label{subsec:top-obstr}

For Cantor sets in $\S^3$ we have the genus and the local genus of Subsection~\ref{subsec:genus} available. The first result states that Cantor Julia sets of hyperbolic UQR maps of $\S^3$ have finite genus.

\begin{thm}[{\cite[Theorem 1.2]{FSV25}}]\label{thm:obstr2}
Let $f:\S^3 \to \S^3$ be a hyperbolic UQR map for which $J(f)$ is a Cantor set. Then there exists $g \in \N \cup \{ 0 \}$ such that the genus of $J(f)$ is $g$.
\end{thm}

This is in fact a consequence of the metric conditions of Subsection~\ref{subsec:metric-obstr}.

\begin{prop}[{\cite[Lemma 6.1]{FSV25}}]
\label{prop:genus-bound}
For each $c\geq 1$ there is a finite collection of handlebodies in $\R^3$ with the following property. If $X\subset\R^3$ is compact, $c$-uniformly perfect and $c$-uniformly disconnected, then $X$ has a defining sequence in which every component is the image of one of these handlebodies under a similarity. In particular, the genus of $X$ is bounded by a constant which depends only on $c$.
\end{prop}

Roughly speaking, uniform disconnectedness splits $X$, at each scale $r$, into pieces of diameter comparable to $r$ which are at distance comparable to $r$ from each other. A neighbourhood of such a piece which is a union of cubes of side length comparable to $r$ consists of a bounded number of cubes, so that only finitely many shapes arise, and as in the proof of Theorem~\ref{thm:Armentrout} each of them can be modified to be a handlebody. The existence of Cantor sets of infinite genus is due to \v{Z}eljko \cite[Theorem 5]{Z1}, and in the next example we give a different construction.

\begin{example}\label{ex:infinitegenus}
For each $n\in\N$ let $p_n=(2^{-n},0,0)\in\R^3$, let $B_n= B^3(p_n,2^{-n-2})$, and let $E_n \subset B_n$ be a Cantor set of genus $n$. Define now
\[ E = \{(0,0,0)\} \cup \bigcup_{n\in\N} E_n. \]
It is not difficult to see that $E$ is a Cantor set and $g(E) \geq g(E_n)$ for every $n\in\N$. Therefore, $g(E)=\infty$ and by Theorem \ref{thm:obstr2}, $E$ cannot be the Julia set of a hyperbolic UQR map.
By Proposition~\ref{prop:genus-bound}, whatever the choice of the sets $E_n$, the set $E$ fails to be uniformly perfect or fails to be uniformly disconnected.
\end{example}

Our next result is a genuinely topological obstruction. Recall that the \emph{grand orbit} of a point $x$ is the set of points $y$ such that $f^k(x)=f^l(y)$ for some $k,l\geq 0$.

\begin{thm}[{\cite[Theorem 1.3]{FSV25}}]
\label{thm:grand-orbit}
Let $f:\S^3 \to \S^3$ be a hyperbolic UQR map with $J(f)$ a Cantor set, and let $x\in J(f)$. Then $g_y(J(f))=g_x(J(f))$ for every $y$ in the grand orbit of $x$.
\end{thm}

\begin{proof}
It is enough to show that $g_{f(x)}(J(f))=g_x(J(f))$ for every $x\in J(f)$. By Proposition~\ref{prop:hyperbolic}(i), $f$ is a homeomorphism from a neighbourhood $U$ of $x$ onto a neighbourhood $V$ of $f(x)$, and $f(J(f)\cap U)=J(f)\cap V$ by complete invariance. So the claim follows from Lemma~\ref{lem:local-genus}.
\end{proof}

Since the backward orbit of every point of $J(f)$ is dense in $J(f)$, by Proposition~\ref{prop:julia-basic}(iv), we obtain the following.

\begin{thm}[{\cite[Corollary 1.4]{FSV25}}]\label{thm:obstr3}
Let $f:\S^3 \to \S^3$ be a hyperbolic UQR map with $J(f)$ a Cantor set. Suppose there exists $x\in J(f)$ with $g_x(J(f))=g$. Then the set of points in $J(f)$ for which the local genus is $g$ is dense in $J(f)$.
\end{thm}

Thus the local genus takes finitely many values on $J(f)$, by Theorem~\ref{thm:obstr2}, and the sets on which it takes these values are completely invariant and dense. In particular, \v{Z}eljko's Cantor sets of genus $g\geq 2$ from Example~\ref{ex:genus-g}, in which a single point has local genus $g$, are not Julia sets of hyperbolic UQR maps. The next example shows that, in contrast to $\S^2$ and Theorem~\ref{thm:UQR2dim}, uniform perfectness and uniform disconnectedness do not characterize the Julia sets of hyperbolic UQR maps of $\S^3$ among Cantor sets.

\begin{example}\label{ex:twogenera}
Let $B_1,B_2$ be two disjoint closed balls in $\S^3$. Let $E_1$ be a rescaled copy of the standard Cantor set $\mathcal{C}$ inside $B_1$, and let $E_2$ be a rescaled copy of the Antoine necklace $\mathcal{A}$ inside $B_2$. The set $E = E_1\cup E_2$ is a uniformly perfect and uniformly disconnected Cantor set. Furthermore, the set $\{x\in E : g_x(E)=0\}=E_1$ which is not dense in $E$. Therefore, by Theorem \ref{thm:obstr3}, there exists no hyperbolic UQR map of $\S^3$ that has $E$ as its Julia set.
\end{example}

On the other hand, by Theorem~\ref{thm:realization}, the set $E$ is the Julia set of a hyperbolic UQR map of $\S^4$. So the increase in dimension in that theorem cannot be avoided. Compare Example~\ref{ex:twogenera} with the Julia set in Theorem~\ref{thm:multiplegen} for $g=1$. Both Cantor sets have genus one, and in both the local genus takes exactly the values $0$ and $1$. What distinguishes them is how the points of local genus $0$ are distributed.

\subsection{Quasiregular taming}
\label{subsec:QRunif}

Theorems~\ref{thm:DS}, \ref{thm:MM} and~\ref{thm:Vel} give three senses in which a compact, uniformly perfect and uniformly disconnected set $X\subset\R^n$ is a copy of $\cC$. It is a quasisymmetric image of $\cC$ as a metric space, for $n=2$ it is the image of $\cC$ under a quasiconformal map of $\S^2$, and for $n\geq 3$ it is the image of $\cC$ under a quasiconformal map of $\S^{n+1}$. In $\S^3$ itself no such map exists if $X$ is wild, and by \cite[Proposition 1.4]{FV} not always if $X$ is tame, see Subsection~\ref{subsec:qc-taming}. The authors and Stoertz showed that if quasiconformal maps are replaced by quasiregular maps, then $X$ can always be mapped onto $\cC$ within $\R^3$.

\begin{thm}[{\cite[Theorem C.1]{FSV25}}]\label{thm:QRunif}
If $X\subset \R^3$ is compact, uniformly perfect, and uniformly disconnected, then there exists a quasiregular $f:\R^3 \to \R^3$ such that $f(X)=\mathcal{C}$.
\end{thm}

Theorem \ref{thm:QRunif} is quantitative in that the quasiregularity constant and the constants of uniform perfectness and uniform disconnectedness are quantitatively related. The advantage of Theorem \ref{thm:QRunif} compared to Theorem \ref{thm:Vel} for $n=3$ is that no dimension increase is needed, and the disadvantage is that quasiregularity is weaker than quasiconformality.

The proof starts from the defining sequence of Proposition~\ref{prop:genus-bound}. Removing from a handlebody of the defining sequence the interiors of the handlebodies of the next generation which it contains leaves a compact piecewise linear manifold with boundary, and up to similarity only finitely many such pieces arise. The set $\cC$ has a defining sequence consisting of cubes, and the corresponding pieces are cubes with smaller cubes removed. The boundary of each handlebody is mapped onto the boundary of a cube by a piecewise linear branched cover, which is where the classification of surfaces is used, and these maps are extended over the pieces by the extension theorem of Berstein and Edmonds \cite{BE79,PRW}, as in the third row of \eqref{eq:FW-pieces}. Since there are finitely many pieces up to similarity, finitely many extensions are needed, and so the resulting map is quasiregular. This is the unlinking of Subsection~\ref{subsec:s3} carried out at every scale, and it is in the spirit of the quasiregular maps of $\S^3$ constructed by Heinonen and Rickman \cite{HR98}, whose branch sets contain an Antoine's necklace.

The branching in Theorem~\ref{thm:QRunif} cannot be avoided, and it has to take place on $X$ itself.

\begin{prop}
\label{prop:must-branch}
Let $X\subset\R^3$ be a Cantor set and let $f\colon\R^3\to\R^3$ be a quasiregular map such that $f(X)=\cC$. If $x\in X$ and $g_x(X)>0$, then $x$ lies in the branch set of $f$.
\end{prop}

\begin{proof}
Suppose that $f$ is injective on a neighbourhood $U$ of $x$. Shrinking $U$, we may assume that $X\cap U$ is a compact and relatively open subset of $X$, and hence a Cantor set. Then $Y=f(X\cap U)$ is a Cantor set contained in a line, so it is tame and $g_{f(x)}(Y)=0$ by Example~\ref{ex:tame}. Since $f$ maps $U$ homeomorphically onto $f(U)$ and $Y\cap f(U)=f(X\cap U)$, Lemma~\ref{lem:local-genus} gives $g_x(X)=0$.
\end{proof}

\begin{cor}
\label{cor:branch-genus}
For every $g\in\N$ there is a quasiregular map $f:\R^3\to\R^3$ whose branch set contains a Cantor set $X$ with $g_x(X)=g$ for all $x\in X$.
\end{cor}

Indeed, the Cantor set $X_g$ of Example~\ref{ex:genus-g} is uniformly perfect and uniformly disconnected, by Theorems~\ref{thm:g} and~\ref{thm:obstr1}, so Theorem~\ref{thm:QRunif} applies to it, and by Proposition~\ref{prop:must-branch} every point of $X_g$ is a branch point of the resulting map. For $g=1$, quasiregular maps of $\S^3$ which branch on an Antoine's necklace were constructed by Heinonen and Rickman \cite{HR98}. More generally, since the branch set is closed, it contains $X$ whenever the points of positive local genus are dense in $X$.

\section{Open Problems}
\label{s:open}

\subsection*{Cantor Julia sets of rational maps}
 
By Theorem~\ref{thm:gap-ratios}, a Cantor set in $\R$ with discrete gap ratios is not the Julia set of a rational map, and by Proposition~\ref{prop:selfsimilar} this covers the middle-$\lambda$ Cantor sets and, more generally, the self-similar Cantor sets in $\R$ satisfying the strong separation condition whose contraction ratios are all powers of a common number. If two of the contraction ratios $r_i$ and $r_j$ are such that $\log r_i/\log r_j$ is irrational, then the ratios of gap lengths are dense in $(0,\infty)$ and the argument says nothing. The simplest example is the attractor of $x\mapsto x/3$ and $x\mapsto x/4+3/4$.

\begin{prob}[{\cite[Question 1.5]{Fle1}}]
\label{prob:linear}
Let $X\subset\R$ be a self-similar Cantor set satisfying the strong separation condition, whose contraction ratios are not all powers of a common number. Can $X$ be the Julia set of a rational map? Can a self-similar Cantor set in $\R^2$ which is not contained in a line be the Julia set of a rational map?
\end{prob}

More ambitiously, one can ask for a characterization of the Cantor sets in $\R$ which are Julia sets of rational maps. By Subsection~\ref{subsec:ternary} the closure of the ratio set of such a Cantor set is uncountable, and the Julia sets of $z^2+c$ for real $c<-2$ show that the class is not empty.

The second problem asks how far $\cC$ is from being the Julia set of a rational map. For a UQR map $g$ of $\S^2$, let $K'(g)$ be the smallest $K'$ such that every iterate of $g$ is $K'$-quasiregular, and let
\[ K(\cC)=\inf\{K'(g) : g \text{ is a UQR map of } \S^2 \text{ with } J(g)=\cC\}. \]
By Theorem~\ref{thm:UQR2dim} the infimum is taken over a non-empty set. A $1$-quasiregular map of $\S^2$ is a rational map, so by Theorem~\ref{thm:ternary} there is no such $g$ with $K(g)=1$, but this does not show that $K(\cC)>1$.

\begin{prob}[{\cite[Question 1.4]{Fle1}}]
\label{prob:K}
Is $K(\cC)>1$? Is the infimum in the definition of $K(\cC)$ attained?
\end{prob}

In view of Theorem~\ref{thm:sullivan-tukia}, $K(\cC)=1$ would mean, roughly speaking, that $\cC$ is the image of Julia sets of rational maps under quasiconformal maps of $\S^2$ with dilatation arbitrarily close to $1$. The same question can be asked for any uniformly perfect and uniformly disconnected Cantor set in the plane. The related question of when two Cantor sets are equivalent under a quasiconformal map of the sphere is studied by Shiga \cite{Shiga22}. 

\subsection*{Maps which are not hyperbolic}

Every UQR map with a Cantor Julia set constructed in Section~\ref{s:realize} is hyperbolic, and every obstruction in Section~\ref{s:obstr} is proved for hyperbolic maps. In the plane there is a rich supply of rational maps with Cantor Julia sets which are not hyperbolic, starting with Example~\ref{ex:cubic}. Theorems~\ref{thm:BH} and~\ref{thm:QY} describe exactly which polynomials have Cantor Julia sets. In higher dimensions nothing is known, see \cite{FV}.

\begin{prob}
    \label{prob:nonhyp}
Is there a UQR map $f$ of $\S^n$, for $n\geq 3$, which is not hyperbolic and whose Julia set is a Cantor set? Can the Julia set of such a map meet the branch set? Can it have Hausdorff dimension $n$?
\end{prob}

Recall that the branch set of a UQR map of $\S^n$, $n\geq 3$, has no isolated points. So a branch point in $J(f)$ would be a limit of other branch points, in contrast to a critical point of a rational map which lies in its Julia set. For the last question, recall from Corollary~\ref{cor:wild-julia} and its proof that the Julia set of a hyperbolic UQR map has dimension less than $n$ when it is a Cantor set, so that an analogue of Theorem~\ref{thm:yang} would require a map that is not hyperbolic. If such maps exist, it is not known whether their Julia sets must be uniformly disconnected or, for $n=3$, of finite genus.

For maps of polynomial type, the objects in Branner--Hubbard theory all make sense: the bounded orbit set $BO(f)$, its components, and the branch set in place of the set of critical points. By \cite{Nic26} there are UQR maps of polynomial type with Cantor Julia sets in every dimension, but in all known examples the whole branch set escapes.

\begin{prob}
\label{prob:BH}
Let $f:\R^n \to \R^n$, for $n\geq 3$, be a UQR map of polynomial type. Find conditions on the components of $BO(f)$ which meet the branch set of $f$ under which $J(f)$ is a Cantor set. For example, is $J(f)$ a Cantor set if and only if no component is periodic, as in Theorem~\ref{thm:QY}?
\end{prob}

\subsection*{Cantor Julia sets in dimension three}

By Sections~\ref{s:realize} and~\ref{s:obstr}, a Cantor set in $\S^3$ which is the Julia set of a hyperbolic UQR map is uniformly perfect and uniformly disconnected, has finite genus, and each value of its local genus is attained on a dense subset. These conditions are not known to be sufficient, even for tame Cantor sets. A Cantor set which is the image of $\cC$ under a quasiconformal map of $\S^3$ is a Julia set, by Theorem~\ref{thm:cantor}, but there are tame, uniformly perfect and uniformly disconnected Cantor sets in $\S^3$ which are not of this form, see \cite[Proposition 1.4]{FV}.

\begin{prob}
    \label{prob:tame}
Which tame Cantor sets in $\S^3$ are Julia sets of hyperbolic UQR maps? In particular, if $f$ is a hyperbolic UQR map of $\S^3$ and $J(f)$ is a tame Cantor set, is $J(f)$ the image of $\cC$ under a quasiconformal map of $\S^3$?
\end{prob}

\begin{prob}
    \label{prob:characterize}
Characterize the Cantor sets in $\S^3$ which are Julia sets of hyperbolic UQR maps.
\end{prob}

We saw in Theorem \ref{thm:multiplegen} that Cantor Julia sets of hyperbolic UQR maps can have at least two different local genera, but by Theorem \ref{thm:obstr2}, can have at most finitely many. Can such Julia sets have any prescribed finite collection of genera? This question was raised in \cite{FSV25}.

\begin{prob}\label{prob:multiplegenera}
Let $A\subset \N\cup\{0\}$ be a finite nonempty set. Is there a hyperbolic UQR map $f:\S^3\to\S^3$ such that $\{g_x(J(f)) : x\in J(f)\} = A$?
\end{prob}

It is not hard to construct Cantor sets with any prescribed set of local genera. For example, if $A=\{a_1,\dots,a_n\}$, choose mutually disjoint closed balls $B_1,\dots,B_n$ and in each ball put a Cantor set $X_i$ so that $g_x(X_i)=a_i$ for all $x\in X_i$. Now take $X=X_1\cup\cdots\cup X_n$ and we have that $\{g_x(X) : x\in X\} = A$. However, by Theorem \ref{thm:obstr3}, $X$ is not the Julia set of a hyperbolic UQR map, that is where the true difficulty of Problem \ref{prob:multiplegenera} lies. Theorem \ref{thm:g} says that the answer to this problem is yes if $A$ has only one element, while an adaptation of the techniques of Theorem \ref{thm:multiplegen} can give a positive answer if $A$ contains only two elements.

For tame Cantor Julia sets of hyperbolic UQR maps the possible dimensions are known. By Theorem~\ref{thm:NR}(i), every pair $0<h\leq p<n$ occurs as the Hausdorff and packing dimensions of such a Julia set, in every dimension $n\geq 2$. The wild Cantor Julia sets in $\S^3$ constructed in Section~\ref{s:realize} are all self-similar, and it is not clear how special these are. For wild Cantor Julia sets of hyperbolic maps the Hausdorff dimension lies in $[1,3)$ by Corollary~\ref{cor:wild-julia}, and this is all we know in general.

\begin{prob}
\label{prob:dimension}
\begin{enumerate}[(i)]
\item Are the self-similar Antoine's necklaces of Rushing, described after Theorem~\ref{thm:rushing}, Julia sets of UQR maps of $\S^3$?
\item Which numbers in $[1,3]$ are the Hausdorff dimensions of wild Cantor Julia sets in $\S^3$, and which pairs $(h,p)$ occur as their Hausdorff and packing dimensions?
\item For $g\geq 1$, let $d_g$ be the infimum of $\dim_H J(f)$ over all hyperbolic UQR maps $f$ of $\S^3$ for which $J(f)$ is a Cantor set of genus $g$. Is $d_g >1$? How does $d_g$ depend on $g$?
\end{enumerate}
\end{prob}

A positive answer to (i) would show that every number in $(1,3)$ occurs in (ii). The difficulty is that the branched cover which unlinks the necklace in the proof of Theorem~\ref{thm:FW} uses the rotational symmetry of the chain of tori, which Rushing's chains do not have. Part (iii) is a version for Julia sets of the question of how genus and Hausdorff dimension are related \cite[Question 13]{GR07}. For Cantor sets in general there is no relation, since by Subsection~\ref{subsec:wild-dim} every wild Cantor set in $\R^3$ is equivalently embedded to one of Hausdorff dimension one, but the Julia set of a hyperbolic map is uniformly disconnected, and its geometry is much more constrained. For (ii), note that a quasiconformal image of a Julia set is again a Julia set, so the question concerns all quasiconformal images of the known examples and not only the self-similar sets themselves. The tame case was settled in \cite{NicRos26} in exactly this way, by finding quasiconformal maps of $\R^n$ which change the dimensions of a Cantor set in a prescribed manner. It would also be interesting to know whether the constant $K^{1/(n-1)}$ in Theorem~\ref{thm:NR}(iii) is best possible.

\subsection*{Higher dimensions}

In dimension $n\geq 4$ the only wild Cantor Julia sets known are those of Theorem~\ref{thm:PW}, in dimension four, and there are no known obstructions beyond uniform perfectness and, for hyperbolic maps, uniform disconnectedness.

\begin{prob}
    \label{prob:highdim}
\begin{enumerate}[(i)]
\item For $n\geq 5$, is there a UQR map of $\S^n$ whose Julia set is a wild Cantor set?
\item For $n\geq 4$, is there a self-similar wild Cantor set in $\R^n$ \cite[Question 2]{GR07}, and if so, is it the Julia set of a UQR map?
\item Is there an invariant of Cantor sets in $\R^n$, for $n\geq 4$, which plays the role of the genus in dimension three?
\item Does Theorem~\ref{thm:sbosc} hold in $\R^n$ for $n\geq 4$?
\end{enumerate}
\end{prob}

In (ii), a quasiregular extension method which works in every dimension is available from \cite{PW2}, and the missing ingredient is the Cantor set. The existence of wild Cantor sets in $\R^n$, for $n\geq 4$, of every Hausdorff dimension in $(n-2,n]$ also appears to be open, see Remark~\ref{rem:rushing-higher}.

\subsection*{Quasiregular and BLD taming} 
A basic ingredient in the proof of the quasiregular taming theorem, Theorem~\ref{thm:QRunif}, is the classical classification of surfaces that states every closed, connected, orientable PL surface is PL homeomorphic to the boundary of one of the standard handlebodies $\mathcal{S}_g$ of Subsection~\ref{subsec:genus}. This is what allows the boundary of each handlebody in the defining sequence to be mapped onto the boundary of a cube by a PL branched cover. There is no comparably simple classification of closed PL manifolds of dimension three and above, and this is the main obstruction to proving Theorem~\ref{thm:QRunif} in higher dimensions.

\begin{prob}
Let $X\subset \R^n$, $n\geq 4$, be a uniformly perfect and uniformly disconnected set. Is there a quasiregular map $f:\R^n \to \R^n$ such that $f(X)=\cC$?
\end{prob}

A similar question can be asked for BLD maps in place of quasiregular maps, although in this case the situation is more complicated as there exists no bi-Lipschitz analogue of Theorem \ref{thm:DS}. Instead of prescribing geometric conditions, we assume that the Cantor set is already bi-Lipschitz equivalent to $\cC$.

\begin{prob}
Let $X\subset \R^n$, $n\geq 3$, be a Cantor set that is bi-Lipschitz to $\cC$. Is there a BLD map $f:\R^n \to \R^n$ such that $f(X)=\cC$?
\end{prob}

In two dimensions, this follows from a more general result of MacManus \cite{MM1} where one can actually replace BLD by bi-Lipschitz (in short, every bi-Lipschitz image of $\cC$ in $\R^2$ is \emph{bi-Lipschitzly tame}).

\subsection*{Conformal models and measures}

The UQR maps with Cantor Julia sets which are described in detail in Section~\ref{s:realize} are conformal on a neighbourhood of the Julia set, or are quasiconformal conjugates of such maps. For these maps the Julia set is a quasiconformal image of the attractor of an iterated function system of M\"obius maps, the restriction of the map to its Julia set is conjugate to a full shift, and the dimension theory of Subsection~\ref{subsec:dimension} is available for the conformal model. It does not transfer to the Julia set itself. For the conformal model the Hausdorff and packing dimensions agree, whereas by Theorem~\ref{thm:NR}(i) they need not agree after a quasiconformal conjugation. For $n=2$ this is the general situation, by Theorem~\ref{thm:sullivan-tukia}.

\begin{prob}
    \label{prob:model}
Let $f$ be a hyperbolic UQR map of $\S^n$, for $n\geq 3$, whose Julia set is a Cantor set.
\begin{enumerate}[(i)]
\item Is there a quasiconformal map $h$ of $\S^n$ such that $h\circ f \circ h^{-1}$ is conformal on a neighbourhood of its Julia set?
\item Is the restriction of $f$ to $J(f)$ topologically conjugate to the one-sided full shift on $\deg f$ symbols?
\end{enumerate}
\end{prob}

For rational maps, (ii) is proved by finding a closed disk in the Fatou set which contains all the critical values and is mapped into its interior, so that the preimage of the complementary disk consists of $\deg f$ disks on which the map is injective. When $J(f)$ is wild, there is no such ball, since its existence would give a defining sequence for $J(f)$ consisting of balls.

Finally, Okuyama and Pankka \cite{OP14} showed that every UQR map $f$ of $\S^n$ with $\deg f \geq 2$ has an equilibrium measure, which is invariant, balanced and non-atomic, and whose support is $J(f)$. It is the analogue of the measure of maximal entropy of a rational map. It would be interesting to describe this measure when $J(f)$ is a Cantor set, and to compare its dimension with the Hausdorff dimension of $J(f)$.

\bibliographystyle{alpha}
\bibliography{CantorJulia}

\end{document}